\documentclass[11pt,a4paper]{amsart}
\usepackage{graphicx}
\usepackage{rotating}
\usepackage[margin=3cm]{geometry}
\usepackage{lscape}
\usepackage[english]{babel}
\usepackage{amsmath,amssymb,amsthm,mathtools}
\usepackage[utf8]{inputenc}
\usepackage{todonotes}
\usepackage{enumitem}
\usepackage{verbatim}
\usepackage{tikz}
\usepackage{float}
\usetikzlibrary{calc}

\newcommand{\diagnode}[2]{\fill #1 circle (.1) [above] node{\tiny #2}; }

\newcommand*{\C}{\mathbb{C}}
\newcommand*{\Tr}{\mathrm{Tr}}
\newcommand*{\End}{\mathrm{End}}
\newcommand*{\Dn}{\mathrm{SO}(V,\langle , \rangle)}
\title{The Norton Inequality for Chayet--Garibaldi algebras}
\author{Maurice Chayet}
\author{Jari Desmet}
\date{}
\makeatletter
\@namedef{subjclassname@2020}{%
  \textup{2020} Mathematics Subject Classification}
\makeatother

\usepackage{hyperref}
\usepackage[capitalize,noabbrev]{cleveref}

\numberwithin{equation}{section}
\newtheorem{lemma}[equation]{Lemma}
\newtheorem{proposition}[equation]{Proposition}
\newtheorem{theorem}[equation]{Theorem}
\newtheorem{corollary}[equation]{Corollary}
\theoremstyle{definition}
\newtheorem{definition}[equation]{Definition}
\theoremstyle{remark}
\newtheorem{remark}[equation]{Remark}

\AddToHook{env/lemma/begin}{\crefalias{equation}{lemma}}

\AddToHook{env/proposition/begin}{\crefalias{equation}{proposition}}
\AddToHook{env/theorem/begin}{\crefalias{equation}{theorem}}
\AddToHook{env/definition/begin}{\crefalias{equation}{definition}}
\AddToHook{env/corollary/begin}{\crefalias{equation}{corollary}}
\AddToHook{env/remark/begin}{\crefalias{equation}{remark}}

\begin{document}
\begin{abstract}
    In 2021, Maurice Chayet and Skip Garibaldi described a construction which associates to each simple Lie algebra $\mathfrak{g}$, a commutative non-associative unital algebra $A(\mathfrak{g})$. These algebras are naturally endowed with an ``associative'' $\operatorname{ad}\mathfrak{g}$-invariant non-degenerate bilinear form, which is positive definite when $\mathfrak{g}$ is a compact real form of a simple Lie algebra $\mathfrak{g}_{\C}$ over the complex numbers.

    We show that for a compact real form $\mathfrak{g}$ of exceptional type (i.e., $G_2$, $F_4$, $E_6$, $E_7$ and $E_8$), the algebra $A(\mathfrak{g})$ satisfies Norton's inequality, a crucial property shared with the Griess algebra. Moreover, we present a model for $A(\mathfrak{so}(n))$ which allows us to establish that the Norton inequality holds if and only if $n\leq 20$.
\end{abstract}
\maketitle

\section{Introduction}
In 1980 Robert Griess \cite{Griess} described the largest of the sporadic finite simple groups $\mathbb{M}$, known as the Monster, as a group of automorphisms of a commutative non-associative algebra with unit $B$. The Griess algebra $B$ of dimension $196\, 884$ is endowed with a co-unit $\tau\colon B\to \mathbb{R}$ satisfying the following properties:
\begin{enumerate}
    \item\label{mposdef} $\tau(xy) \text{ for } x,y\in B$  defines an $\mathbb{M}$-invariant positive definite bilinear form on $B$.
    \item\label{massoc} $\tau$ is associative in the sense that 
    \[\tau((xy)z) =\tau(x(yz)) \quad \text{for all } x,y,z\in B.\]
\end{enumerate}
    
In 1985, John Conway gave a simplified construction of the Griess algebra $B$ \cite{conway}, and established in particular the fact that $B$ satisfies the so-called \emph{Norton inequality}
\begin{equation}\label{eq:norton}
    N(x,y) \coloneqq \tau(x^2y^2) - \tau((xy)^2) \geq 0 \quad\text{for all } x,y\in B.
\end{equation}

Despite dating back over 40 years, the Norton inequality still remains a rather mysterious property. Masahiko Miyamoto showed in \cite{miy} that Griess algebras coming from unitary OZ VOA's satisfy the Norton inequality, and it was included by Alexander Ivanov in his definition of Majorana algebras \cite{ivanov}. As evidenced by the recent preprint \cite{castilloramirez}, \eqref{eq:norton} has strong implications on the structure of idempotents in the algebra.

In his PhD dissertation \cite{jariphd}, Jari Desmet conjectured the possibility for the algebras $A(\mathfrak{g})$ to also satisfy Norton's inequality. The object of the present article is to show that this is indeed the case when $\mathfrak{g}$ is a compact real form of exceptional type, while it is not true for classical types in general.

An attempt to provide a framework for understanding the Norton inequality was initiated by Daniel Fox in \cite{dfox}. In his framework of sectional nonassociativity, metrized algebras satisfying the Norton inequality are formally analogous to Riemannian manifolds of positive sectional curvature. We believe that this work provides additional observations to further develop the theory of metrized algebras.

As an application, the results in this paper in particular show that the generalization of Griess algebras proposed in \cite{DO} do not satisfy the Norton inequality under the same conditions as usual Griess algebras.

The result that exceptional Chayet-Garibaldi algebras satisfy the Norton inequality appears surprising at first sight. After all, there is a priori no reason to expect any algebra to satisfy \eqref{eq:norton}. However, it is worth mentioning that the connection between the two settings seems to run deeply, as recently shown by Tom De Medts and Louis Olyslager \cite{DMO}. Indeed, the two mentioned authors describe $A(\mathfrak{g})$ as a substructure of the simple vertex algebra $L_{\hat{\mathfrak{g}}}(1,0)$ which arises from the affine Lie algebra $\hat{\mathfrak{g}}$, much in the same way that the Griess algebra $B$ is a substructure of the Moonshine module $V^\natural$ \cite{FLM}. This connection was made even more precise in \cite{DO}, where it was shown that the class of algebras under consideration here are straightforward generalizations of Griess algebras to VOAs of strong CFT type.

\subsection*{Outline of the paper}
In the exceptional case, we first prove that \eqref{eq:norton} holds for $A(\mathfrak{e}_8)$ (\cref{prop:e8norton}). This is done by reinterpreting the Norton inequality in terms of a Casimir-like operator $\Gamma$ on the alternating square of (the deunitalization of) the algebra $A(\mathfrak{e}_8)$ (see Proposition~\ref{prop:nortonGm}). By introducing yet another Casimir-like operator $\Omega$ and computing their eigenvalues on the irreducible components, we are able to show \eqref{eq:norton} for the Chayet--Garibaldi $A(\mathfrak{e}_8)$ coming from a real compact Lie algebra of type $E_8$. Furthermore, we show that the Norton inequality is hereditary (\cref{lem:heredity}). That is, if $\mathfrak{g}$ is a simple subalgebra of $\mathfrak{g}^\prime$ of Dynkin index 1 and $A(\mathfrak{g}^\prime)$ satisfies \eqref{eq:norton}, then so does $A(\mathfrak{g})$. This proves \eqref{eq:norton} for all exceptional types, since the chain of embeddings $\mathfrak{g}_2\subseteq \mathfrak{f}_4 \subseteq \mathfrak{e}_6 \subseteq \mathfrak{e}_7 \subseteq \mathfrak{e}_8$ is a chain of Dynkin index $1$ embeddings \cite{D55}.

In the second part, we provide a simple combinatorial model for $A(\mathfrak{so}_n)$ using similar techniques to \cite{DG2} (\cref{thm:model}). This model allows us to prove the Norton inequality holds for  $A(\mathfrak{so}_{n})$ if and only if $n\leq 20$ (\cref{prop:nortonso}). As a side result, we obtain that $\mathrm{Aut}(A(G))^\circ = G/Z(G)$ for groups $G$ of type $B$ and $D$ (\cref{cor:autom}).

\subsection*{Acknowledgments and AI declaration} We used Claude Opus 5/5.5 for proofreading, and in two more specific instances. It was used to produce the example given in \cref{prop:nortonso} as well as to help optimize the code accompanying the paper at \url{https://github.com/jaridsmt/chayet-desmet-master}.
\section{Notational conventions and background}
\subsection{Simple complex Lie algebras and their compact forms} Throughout this article, $\mathfrak{g}_\C$ will designate a simple Lie algebra over the complex numbers, and $\theta$ will denote a Cartan involution, an antilinear involutive automorphism of $\mathfrak{g}_\C$ whose fixed point set $\mathfrak{g}$ is a compact real form of $\mathfrak{g}_\C$. We recall the properties of $\theta$:
\begin{enumerate}
    \item $\theta(\lambda X) = \bar{\lambda}\theta(X)$ for all $\lambda\in \C, x\in \mathfrak{g}_\C$ and $\theta^2 = \mathrm{id}_{\mathfrak{g}_\C}$, with $\bar{.}$ being complex conjugation,
    \item $\mathfrak{g} = \{X \in \mathfrak{g}_\C \mid \theta(X) = X\}$ is a real Lie algebra of compact type,
    \item the Killing form $K$ satisfies 
    \[K(X,\theta(X)) < 0  \text{ for all } X \in \mathfrak{g}_\C\setminus \{0\}.\]
\end{enumerate}
In particular, the Killing form $K$ is negative definite on $\mathfrak{g}$. 

We can define the transpose of an operator in $\End(\mathfrak{g}_\C)$ via the Killing form as 
\begin{equation}
    K(T(X),Y) = K(X,T^t(Y)) \text{ for all } T \in \End(\mathfrak{g}_\C), X,Y\in \mathfrak{g}_\C.
\end{equation}
Similarly, we define the Hermitian adjoint in $\End(\mathfrak{g}_\C)$ via the Hermitian form $K_\theta(X,Y) = K(X,\theta(Y))$ as
\begin{equation}\label{eq:hermitian}
    K_\theta(T(X),Y) = K_\theta(X,T^*(Y)), T\in \End(\mathfrak{g}_\C), X,Y\in \mathfrak{g}_\C
\end{equation}
We choose $\mathfrak{h}_\C$ to be a maximal abelian $\theta$-stable subalgebra of $\mathfrak{g}_\C$ and let $R(\mathfrak{h}_\C, \mathfrak{g}_\C)$ designate the root system associated with $\mathfrak{h}_\C$. We will simply write $R$ for the root system when there is no risk of confusion. 

It follows from \eqref{eq:hermitian} that $\operatorname{ad}(H)^* = - \operatorname{ad}(\theta(H))$ for all $H\in \mathfrak{h}_\C$. Thus, $\mathfrak{h}_\C$ decomposes into Hermitian and skew Hermitian elements:
\[\mathfrak{h}_\C = \mathfrak{h}\oplus i \mathfrak{h} \subset i\mathfrak{g} \oplus \mathfrak{g},\]
where $\mathfrak{h} = \{H \in \mathfrak{h}_\C \mid \theta(H) = -H \}$.

Clearly, the roots $\alpha\in R$ take real values on $\mathfrak{h}$. Given a positive system of roots $R^+$, $\alpha\in R^+$ and $X_\alpha$ a root vector corresponding to $\alpha$, we observe that $\theta(X_\alpha)$ is a root vector corresponding to $-\alpha$, and we normalize the pair $\{X_\alpha , \theta(X_\alpha)\}$ so that 
\begin{equation}
    K(X_\alpha,\theta(X_\alpha))= -1
\end{equation}
As a consequence, we have
\begin{equation}
    [\theta(X_\alpha),X_\alpha] = H_\alpha \in \mathfrak{h},
\end{equation}
where $H_\alpha$ is defined via the Killing form $K(H_\alpha,H) = \alpha(H)$ for all $H\in \mathfrak{h}$.
The Killing form $K$ on $\mathfrak{h}$ induces a canonical bilinear form on the dual $\mathfrak{h}^*$ by the formula (see \cite[p.115-116]{D55})
\begin{equation}\label{eq:canbilform}
    \langle \lambda,\mu\rangle = K(H_\lambda H_\mu) = \operatorname{Tr}(\operatorname{ad}(H_\lambda)\operatorname{ad}(H_\mu))  = 2 \sum_{\alpha\in R^+ }\langle \lambda,\alpha \rangle \langle \mu , \alpha \rangle.
\end{equation}
We write $h^\vee$ for the dual Coxeter number of the root system $R$. That is, $ \langle \beta,\beta \rangle = \frac{1}{h^\vee}$ if $\beta$ is a long root of $R$.

As a consequence of \eqref{eq:canbilform}, we have
\begin{equation}
    h^\vee = \frac{1}{2}\sum_{\alpha\in R^+}\left( \frac{2\langle \alpha,\beta \rangle}{\langle \beta , \beta \rangle} \right)^2 \text{ for a long root  $\beta\in R$.}
\end{equation}
\subsection{The algebra $A(\mathfrak{g}_\C)$}
In this subsection, we recall the construction of the algebras $A(\mathfrak{g}_\C)$ from \cite{chayet2020class}. 

The $\mathfrak{g}_\C$-equivariant isomorphism $\mathfrak{g}_\C \,\widetilde{\to}\, \mathfrak{g}_\C^*\colon X\mapsto K(X,\cdot)$ provided by the Killing form induces $\mathfrak{g}_\C$ equivariant isomorphisms
\begin{align}
    P \colon \mathrm{S}^2(\mathfrak{g}_\C) &\tilde{\to} \mathcal{H}(\mathfrak{g}_\C) = \{T \in \operatorname{End}(\mathfrak{g}_\C)\mid T^t = T\} \label{eq:symmP} \\
    XY &\mapsto P(X,Y) = \frac{1}{2}\left(X\otimes K(\cdot,Y) + Y\otimes K(\cdot,X)\right), \nonumber \\
    Q \colon {\bigwedge}^2(\mathfrak{g}_\C) &\tilde{\to} \mathcal{L}(\mathfrak{g}_\C) = \{T \in \operatorname{End}(\mathfrak{g}_\C)\mid T^t = -T\} \label{eq:altQ}\\
    X\wedge Y &\mapsto Q(X,Y) = \frac{1}{2}\left(X\otimes K(\cdot,Y) - Y\otimes K(\cdot,X)\right). \nonumber
\end{align}
Both identifications \eqref{eq:symmP} and \eqref{eq:altQ} hold identically if we replace $\mathfrak{g}_\C$ by its compact real form $\mathfrak{g}$. 
As described in \cite{chayet2020class}, the algebra $A(\mathfrak{g}_\C)$ is the subspace  of $\mathcal{H}(\mathfrak{g}_\C)$ linearly spanned by elements of the form
\begin{equation}\label{eq:defS}
    S(X,Y) = h^\vee \operatorname{ad}(X)\bullet\operatorname{ad}(Y) + P(X,Y), \quad X,Y \in \mathfrak{g}_\C,
\end{equation}
where $\bullet$ denotes the Jordan product of operators. As a $\mathfrak{g}_\C$-module, $\mathcal{H}(\mathfrak{g}_\C)$ splits as (\cite[Proposition~7.2]{chayet2020class})
\[\mathcal{H}(\mathfrak{g}_\C) = A(\mathfrak{g}_\C) \oplus V(2\tilde{\alpha}).\]
Here $V(2\tilde{\alpha})$ is the irreducible Weyl submodule of $\mathrm{S}^2(\mathfrak{g}_\C)$ of highest weight $2\tilde{\alpha}$, with $\tilde{\alpha}$ the highest root in $R^+$.

We recall the multiplication rule in $A(\mathfrak{g}_\C)$ \cite{chayet2020class}:
\begin{multline}\label{eq:multformula}
    S(XX)\diamond S(YY) =  h^\vee S(\operatorname{ad}(X)^2 Y,Y)+h^\vee S(\operatorname{ad}(Y)^2X,X) \\+ h^\vee S([X,Y],[X,Y]) + K(X,Y)S(X,Y), 
\end{multline}
which can of course be linearized in $X$ and $Y$.

The algebra $A(\mathfrak{g}_\C)$ is naturally endowed with an $\operatorname{ad}(\mathfrak{g}_\C)$-invariant counit 
\begin{equation}
    \tau(x)= \frac{1}{\dim\mathfrak{g}}\mathrm{Tr}(x) \quad x\in A(\mathfrak{g})\subseteq{\mathrm{End}(\mathfrak{g})}.
\end{equation}
As shown in \cite{chayet2020class}, the counit satisfies 
\begin{equation}\label{eq:agposdef}
    \tau(x\theta(x))>0 \text{ for all } x\in  A(\mathfrak{g}_\C)\setminus\{0\},
\end{equation}
\begin{equation}\label{eq:agassoc}
    \tau((x\diamond y)\diamond z) = \tau(x(yz)) \text{ for all } x,y,z \in A(\mathfrak{g}_\C),
\end{equation}
where we have extended the Cartan involution to $A(\mathfrak{g}_\C)$ in the natural way:
\[\theta (S(AB)) = \theta \circ S(AB) \circ \theta = S(\theta(A),\theta(B)).\]
Note that $A(\mathfrak{g})$ coincides with the set of fixed points in $A(\mathfrak{g}_\C)$ under the action of $\theta$. Also, \eqref{eq:agposdef} and \eqref{eq:agassoc} show that $\tau$ restricted to $A(\mathfrak{g})$ satisfies  \eqref{mposdef} and \eqref{massoc} with $\mathbb{M}$-invariance replaced by invariance under the adjoint compact group $\operatorname{Ad}(G)$.
\subsection{Deunitalization}
The natural action of $\mathfrak{g}_\C$ on $A(\mathfrak{g}_\C)$ is given by
\begin{equation}
    D_X(S(AB)) = [\operatorname{ad}X,S(AB)] = S([X,A]B) +S(A,[X,B])
\end{equation}
for $X\in \mathfrak{g}_\C$ and $S(AB)\in A(\mathfrak{g}_\C)$. Moreover, $\mathfrak{g}_\C$ acts as derivations of $A(\mathfrak{g}_\C)$ in view of \eqref{eq:multformula}. As a result, $A(\mathfrak{g}_\C)$ decomposes into $\mathfrak{g}_\C$-modules as $A(\mathfrak{g}_\C) = \C 1 \oplus V_\C$, where $V_\C=\{x\in A(\mathfrak{g}_\C)\mid \tau(x) =0\}$. In what follows, we shall be working extensively with the $\mathfrak{g}_\C$-module $V_\C$, which can be considered the deunitalization of $A(\mathfrak{g}_\C)$.
\begin{definition}
    The deunitalization or skeleton algebra of $A(\mathfrak{g}_\C)$ is the algebra defined on the ``traceless'' module $V_\C$ with commutative multiplication defined by 
    \[ x \times y = xy- \tau(xy)e, \quad x,y\in V_\C.\]
\end{definition}
Note that both the bilinear form $\tau(xy)$ and the trilinear form $\tau(xyz)$ descend to $\mathrm{Ad}(G_\C)$-invariant a nondegenerate bilinear symmetric form $\varphi(x,y) = \tau(xy)$ and a trilinear symmetric form $\phi(x,y,z) = \varphi(x\times y ,z) = \varphi(x,y\times z) = \tau(xyz)$ for $x,y,z\in V_\C$.

We will need to distinguish between the multiplication operation in $A(\mathfrak{g}_\C)$ and the multiplication operation in $V_\C$. To this end, we write $M_x \colon A(\mathfrak{g}_\C) \to A(\mathfrak{g}_\C)$ for the map $y\mapsto xy$ in $A(\mathfrak{g}_\C)$ and $U_x\colon V_\C \to V_\C$ for the map $y\mapsto x\times y$ in $V_\C$.

Note that both $M_x$ and $U_x$ are symmetric operators with respect to the corresponding bilinear forms $\tau$ and $\varphi$.

\subsection{Identifying operators} The $\mathfrak{g}_\C$-equivariant isomorphism $V_\C \tilde{\to} V^*_\C$ provided by the $\mathrm{Ad}(G_\C)$-invariant form $\varphi$ leads to $\mathfrak{g}_\C$-equivariant morphisms as in \eqref{eq:symmP} and \eqref{eq:altQ}:
\begin{align}
    P \colon \mathrm{S}^2(V_\C) &\tilde{\to} \mathcal{H}(V_\C) = \{T \in \operatorname{End}(V_\C)\mid T^t = T\} \label{eq:symmPskel} \\
    xy &\mapsto P(x,y) = \frac{1}{2}\left(x\otimes \varphi(\cdot,y) + y\otimes \varphi(\cdot,x)\right), \nonumber 
\end{align}
\begin{align}
    Q \colon {\bigwedge}^2(V_\C) &\tilde{\to} \mathcal{L}(V_\C) = \{T \in \operatorname{End}(V_\C)\mid T^t = -T\} \label{eq:altQskel} \\
    x\wedge y &\mapsto Q(x,y) = \frac{1}{2}\left(x\otimes \varphi(\cdot,y) - y\otimes \varphi(\cdot,x)\right). \nonumber 
\end{align}
\subsection{Inner product on $\mathrm{End}(V)_\C$}
The Cartan involution $\theta$ lifts to a conjugate involutive automorphism of $A(\mathfrak{g}_\C)$ which fixes the identity $e$. Thus $V_\C$ is $\theta$-stable and according to \eqref{eq:agposdef}, the form $\langle \cdot , \cdot \rangle$ defined by
\[\langle x,y\rangle = \varphi(x,\theta(y)) = \tau(x\theta(y)), x,y\in V_\C\]
is a positive definite hermitian inner product, which is invariant for the compact group $\mathrm{Ad}(G)$. In turn, this induces a positive definite hermitian inner product on $\mathrm{End}_\C(V_\C)$ by the formula
\[\langle T_1,T_2 \rangle = \mathrm{Tr}(T_1{T_2}^*) \quad T_1,T_2\in \mathrm{End}_\C(V_\C)\]
where $T^* = \theta \circ T^t \circ \theta$ is the hermitian adjoint of $T\in \mathrm{End}_\C(V_\C)$ with respect to $\langle \cdot , \cdot \rangle$. This hermitian inner product on $\mathrm{End}_\C(V_\C)$ restricts to hermitian inner products on $\mathcal{L}(V_\C)$ and $\mathcal{H}(V_\C)$.

If we restrict the above notions to $A(\mathfrak{g}) = \mathbb{R}e \oplus V$, then the inner product is simply given by $\langle T_1,T_2 \rangle = \mathrm{Tr}(T_1{T_2}^t)$.
\part{Norton's inequality for compact groups of exceptional type}\label{part:e8}
In this part, we will show \eqref{eq:norton} for $A(\mathfrak{g})$ where $\mathfrak{g}$ is compact real of type $E_8$. Afterwards, we use this result to show the same for any compact real Lie algebra of exceptional type. We first begin with reviewing detailed information about the root system $E_8$.

\section{The algebra of type $E_8$}\label{sec:e8root}
 We follow \cite[Plate VII]{bou46} to describe the root system of type $E_8$. There are $8$ mutually orthogonal functionals $\lambda_1,\dots,\lambda_8\in \mathfrak{h}^*$ such that 
 \[R = \{\pm \lambda_i\pm \lambda_j \mid 1\leq i < j \leq 8\}\cup \left\{  \frac{1}{2}\left(\sum_{i=1}^8 (-1)^{\nu_i} \lambda_i \right) \middle| \sum_{i=1}^8 \nu_i \text{ even} \right\}.\]
 The squared length of any root is given as $|\alpha|^2=2|\lambda|^2$ where $|\lambda|^2 = |\lambda_i|^2$, $i=1,\dots,8$.

 We use the numbering convention for a set of simple roots $\alpha_1,\alpha_2,\dots,\alpha_8$ as given by Bourbaki, see the diagram below.
 \begin{figure}[h]
    \begin{tikzpicture}[line width=1pt, scale=.8, baseline=-.6ex]
		\draw (0,0) -- (4,0);
		\draw (4,0) -- (6,0);
		\draw (2,0) -- (2,1);
		\diagnode{(0,0)}{$\alpha_1$} 
		\diagnode{(1,0)}{$\alpha_3$} 
		\diagnode{(2,0)}{$\alpha_4$}  \diagnode{(2,1)}{$\alpha_2$} 
		\diagnode{(3,0)}{$\alpha_5$} 
		\diagnode{(4,0)}{$\alpha_6$} 
		\diagnode{(5,0)}{$\alpha_7$} 
		\diagnode{(6,0)}{$\alpha_8$} 
	\end{tikzpicture} 
    \caption{The labeling of the Dynkin diagram $E_8$.}
    \label{fig:E_8}
\end{figure}
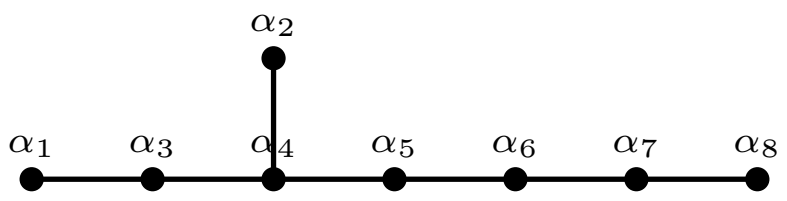

In terms of the functionals $\lambda_i$, we have
\begin{align*}
    \alpha_1 =\frac{1}{2}(\lambda_1+\lambda_8 - \sum_{i=2}^7\lambda_i),\;\alpha_2 =\lambda_1+\lambda_2,\; \alpha_i = \lambda_{i-1}-\lambda_{i-2}, i=3,\dots,8,
\end{align*}
and the set of positive roots is then
\[R^+ = \{\pm\lambda_i+\lambda_j\mid 1\leq i<j\leq 8 \}\cup \left\{\frac{1}{2}\left(\lambda_8 + \sum_{i=1}^7(-1)^{\nu_i}\lambda_i \right)\,\middle|\, \sum_{i=1}^7\nu_i \text{ even}\right\}.\]
The fundamental dominant weights are in this case given by
\begin{align*}
    &\omega_1 = 2\lambda_8,
    &&\omega_2 = \frac{1}{2}(5\lambda_8+\sum_{i=1}^7 \lambda_i ),\\
    &\omega_3 = \frac{1}{2}(-\lambda_1 + 7\lambda_8 +\sum_{i=2}^7 \lambda_i),
    &&\omega_4 = 5\lambda_8 + \sum_{i=3}^7 \lambda_i ,\\
    &\omega_5 = 4\lambda_8+\sum_{i=4}^7 \lambda_i,
    &&\omega_6 = 3\lambda_8 + \sum_{i=5}^{7}\lambda_i, \\\
    &\omega_7 = 2\lambda_8 + \lambda_6+\lambda_7,
    &&\omega_8 = \lambda_7+\lambda_8 .
\end{align*}
The half sum of the positive roots $\delta = \frac{1}{2}\sum_{\alpha\in R^+}\alpha$ can be expressed as:
\begin{equation}\label{eq:halfsumroots}
    \delta = \sum_{i=1}^8 \omega_i = 23\lambda_8 + 6\lambda_7+5\lambda_6 + 4\lambda_5 + 3\lambda_4 +2 \lambda_3 + \lambda_2
\end{equation}
The dual Coxeter number for $(\mathfrak{e}_8)_\mathbb{C}$ is easily computed to be
\begin{equation}
    h^\vee = 30.
\end{equation}
In particular, the squared length of a (long) root $\alpha\in R$ is $|\alpha|^2=\frac{1}{30}$ and $|\lambda_i|^2 = \frac{1}{60}$ for $i=1,\dots,8$.

Recall (\cite{chayet2020class}) that as an $E_8$-module, the algebra $A({(\mathfrak{e}_8)}_\C)$ splits as
\[A({(\mathfrak{e}_8)}_\C) = \C e \oplus V(\omega_1), \]
where $V(\omega_1)$ is the $3875$-dimensional irrep of $E_8$.

Since the deunitalization is irreducible, we can easily establish the following trace identities:
\begin{lemma}\label{lem:trU}
    The following identities hold in the skeleton algebra $V(\omega_1)$:
    \begin{align*}
        \mathrm{Tr}({U_x}^2) &= 882\varphi(x,x) \\
        \mathrm{Tr}({U_x}^3) &= 297\phi(x,x,x) 
    \end{align*}
\end{lemma}
\begin{proof}
    By computing characters (using e.g.\@ SageMath \cite{sagemath}) one can show there are up to scalars a unique quadratic (resp. cubic) $E_8$-invariant form on $V(\omega_1)$. Hence the left-hand sides of the proposition are proportional to the right-hand side, i.e.\@ $\mathrm{Tr}({U_x}^2) = a\varphi(x,x)$ and $\mathrm{Tr}({U_x}^3) = b\phi(x,x,x)$ for constants $a,b\in \mathbb{R}$. 

The proportionality constants $a,b$ can be determined by evaluating $x$ in the idempotent $u= \frac{1}{|\lambda_1|^2}S(H_{\lambda_1}H_{\lambda_1})$, and relating $\mathrm{Tr}(U_x^2)$ resp.\@ $\mathrm{Tr}(U_x^3)$ with $\mathrm{Tr}(M_x^2)$ resp.\@ $\mathrm{Tr}(M_x^3)$ by the formulas
\begin{equation}\label{eq:Mx23}
    \begin{aligned}
    \mathrm{Tr}({M_x}^2)&= (a+2)\tau(x^2)+(d_A-a-2)\tau(x)^2\\
    \mathrm{Tr}({M_x}^3) &= (b+3)\tau(x^3)+3(a-b-1)\tau(x)\tau(x^2) \\&\hspace{3ex}+ (d_A - 3a+2b)\tau(x)^3
\end{aligned}
\end{equation}
where $d_A = \dim(A(\mathfrak{e}_8)) = 3876$.
We postpone the actual computations to Appendix~\ref{app:Mxeig}.
\end{proof}
\section{Two key intertwining operators on $\mathcal{L}(V)$}
We can define two Casimir-like operators on $\mathcal{L}(V)$ as follows:
\begin{definition}
    \begin{enumerate}
        \item For ${\{e_k\}}_k$ a $\varphi$-orthonormal basis of $V= V(\omega_1)$ we define the operator $\Gamma\in \End(\mathcal{L}(V))$ to be
        \[\Gamma(T) = \sum_{k=1}^{\dim(V)} U_{e_k}TU_{e_k} \text{ for } T\in \mathcal{L}(V).\]
        \item For ${\{X_k\}}_k$ a $K$-orthonormal basis of $(\mathfrak{e}_8)_\C$ we define the operator $\Omega\in \End(\mathcal{L}(V))$ to be
        \[\Omega(T) = \sum_{k=1}^{\dim(\mathfrak{g})} \pi(X_k)T\pi(X_k) \text{ for } T\in \mathcal{L}(V).\]
    \end{enumerate}
\end{definition}
Clearly, the definitions of $\Gamma$ and $\Omega$ do not depend on the choice of basis, and both are $\mathrm{Ad}(G)$-equivariant, hence they are intertwining operators for the representation $\mathcal{L}(V)$.

Note that both $\Gamma$ and $\Omega$ are also symmetric relative to the inner product $\langle \cdot, \cdot \rangle$ on $\mathcal{L}(V)$, since
\begin{equation*}
    \langle \Gamma(T_1), T_2 \rangle = -\mathrm{Tr}(\sum_kU_{e_k}T_1U_{e_k}T_2)= -\mathrm{Tr}(\sum_kT_1U_{e_k}T_2U_{e_k}) = \langle T_1 , \Gamma(T_2)\rangle
\end{equation*}
and similarly for $\Omega$.

As an $E_8$-module, we have $\mathcal{L}(V) \cong  \bigwedge\nolimits^2 V$, which decomposes as
\begin{equation}\label{eq:repdecomp}\bigwedge\nolimits^2 V = V(\omega_8)\oplus V(\omega_7)\oplus V(\omega_1+\omega_8)\oplus V(\omega_3)\end{equation}
of respective dimensions $248,30380,779247$ and $6696000$.

Since $\Gamma$ and $\Omega$ are intertwining operators and $\mathcal{L}(V) $ is multiplicity free, they act as scalars on each irreducible component by Schur's lemma. Moreover, it is important to remark that the irreducible components are mutually orthogonal with respect to the inner product $\langle \cdot, \cdot \rangle$ on $\mathcal{L}(V)$.

Hence, a given $Q(x,y)\in \mathcal{L}(V(\omega_1))$ decomposes orthogonally as 
\begin{equation}\label{eq:eltdecomp}
    Q(x,y) = D(x,y)+E_2(x,y)+E_3(x,y)+E_4(x,y)
\end{equation}
in accordance with \eqref{eq:repdecomp}. Here, $D(x,y)$ is a derivation of the algebra $A(\mathfrak{e}_8)$ and its deunitalization $V$.

We can identify the image of $Q(x,y)\in \mathcal{L}(V)$ under the action of $\Gamma$:
\begin{lemma}\label{lem:GmQ}
    Let $V$ be the skeleton algebra of $A(\mathfrak{e}_8)$. Then 
    \[ \Gamma(Q(x,y)) = \frac{1}{2}[U_x,U_y] \text{ for all } x,y\in V. \]
\end{lemma}
\begin{proof}
    Let ${\{e_k \}}_k$ be a $\varphi$-orthonormal basis of $V$, then,
    \begin{multline*}
        \varphi(\Gamma(Q(x,y))u,v) = \sum_k \varphi(Q(x,y)e_k\times u, e_k\times v) \\
        = \frac{1}{2}\sum_k\left(\varphi(e_k\times u, y)\varphi(e_k\times v,x) - \varphi(e_k\times u, x)\varphi(e_k \times v,y)\right)\\
        = \frac{1}{2}\sum_k \left( \varphi(e_k,u\times y)\varphi(e_k, v\times x)- \varphi(e_k,u\times x)\varphi(e_k,v\times y) \right)
        \\= \frac{1}{2}\left( \varphi(u\times y , v\times x) - \varphi(u\times x, v\times y)\right) \\
        = \frac{1}{2}\left( \varphi(U_xU_y(u),v) -\varphi(U_yU_x(u),v) \right) = \frac{1}{2} \varphi([U_x,U_y](u),v)
    \end{multline*}
    for all $u,v\in V$. Hence $\Gamma(Q(x,y)) = \frac{1}{2}[U_x,U_y]$.
\end{proof}
Norton's inequality \eqref{eq:norton} is directly related to a certain positivity condition on the operator $\Gamma+I$, as described in the following proposition.
\begin{proposition}\label{prop:nortonGm}
    Let $\mathfrak{g}$ be a simple Lie algebra of compact type and $V$ the skeleton algebra of $A(\mathfrak{g})$. The following are equivalent:
    \begin{enumerate}[label = \alph*)]
        \item $A(\mathfrak{g})$ satisfies the Norton inequality \eqref{eq:norton}.
        \item The inequality $\langle\Gamma(Q(x,y)), Q(x,y)\rangle+ |Q(x,y)|^2 \geq 0$ holds in $\mathcal{L}(V)$.
    \end{enumerate}
\end{proposition}
\begin{proof}
    Clearly, a) implies b). Indeed, suppose $x,y\in V$. Then $x^2 = x\times x +\tau(x^2)e$, $y^2 = y\times y +\tau(y^2)e$ and $xy = x\times y + \tau(xy)e$. Substituting this into the Norton inequality gives
    \[\langle \Gamma(Q(x,y)), Q(x,y) \rangle +\langle Q(x,y),Q(x,y)\rangle \geq 0.\]

    For the converse, suppose first that $x,y\in V$. Then the previous paragraph shows that b) implies Norton holds for $x,y$. Now, letting $x,y\in A(\mathfrak{g})$ be arbitrary, we can apply the fact that Norton holds for $x-\tau(x)e$, $y-\tau(y)e\in V$. That is, 
    \[\tau((x-\tau(x)e)^2,(y-\tau(y)e)^2) - \tau(((x-\tau(x)e)(y-\tau(y)e))^2)\geq 0.\]
    Expanding the above and simplifying shows that \eqref{eq:norton} holds for arbitrary $x,y\in A(\mathfrak{g})$.
\end{proof}

\subsection{The eigenvalues of $\Gamma$ on $\mathcal{L}(V(\omega_1))$}
Returning to the $A(\mathfrak{e}_8)$ case, the positivity condition on $\langle (\Gamma+I)Q,Q \rangle$ requires a close examination of the eigenvalues of $\Gamma$ on $\mathcal{L}(V(\omega_1))$. These eigenvalues can be obtained exhaustively via direct and indirect computations.
\begin{lemma}
    Let $D\in V(\omega_8) \leq \mathcal{L}(V)$. Then $\Gamma(D) = 441D$.
\end{lemma}
\begin{proof}
    Recall that $D\in \mathrm{Der}(V,\times)$, hence:
    \begin{multline*}
        \varphi(\Gamma(D)u,v) = \mathrm{Tr}(\Gamma(D)Q(u,v))\\
        = \mathrm{Tr}(D\Gamma(Q(u,v))) = \frac{1}{2}\mathrm{Tr}(D[U_u,U_v])\\
        =\frac{1}{2}\mathrm{Tr}([D,U_u]U_v) = \frac{1}{2}\mathrm{Tr}(U_{Du}U_v)\\ 
        = 441\varphi(Du,v) \text{ for all } u,v\in V\qedhere
    \end{multline*}
\end{proof}
Next, we identify highest weight vectors in $V(\omega_3)$ and $V(\omega_1+\omega_8)$.
\begin{lemma}\label{lem:Gmeig}
    Let $\tilde{\alpha}= \lambda_7+\lambda_8$ be the highest root, and $\beta = -\lambda_7+\lambda_8$ be the highest root orthogonal to $\tilde{\alpha}$.
    The following vectors are highest weight in $\bigwedge^2V \cong \mathcal{L}(V(\omega_1))$:
    \begin{enumerate} 
        \item 
        \[v_{\omega_3} = S(X_{\tilde{\alpha}}X_\beta) \wedge S([\theta X_{\alpha_1}, X_\beta]X_{\tilde{\alpha}})\]
        is a highest weight vector of weight $\omega_3 = 4\lambda_8-\alpha_1$.
        \item 
        \[v_{\omega_1+\omega_8} = 2S(X_\beta X_{\tilde{\alpha}})\wedge S(H_\beta X_{\tilde{\alpha}}) + \sum_{\gamma \in C^+} S(X_\gamma,X_{\tilde{\alpha}})\wedge S([\theta X_\gamma, X_\beta],X_{\tilde{\alpha}})\]
        is a highest weight vector of weight $\omega_1+\omega_8 = 3 \lambda_8 + \lambda_7$, where
        \[C^+ = \{\gamma \in R^+ \mid (\gamma,\tilde{\alpha}) = 0,(\gamma,\beta)>0 \text{ and } \gamma \neq \beta \}.\]
    \end{enumerate}
\end{lemma}
\begin{proof}
    Clearly, $v_{\omega_3}$ and $v_{\omega_1+\omega_8}$ are homogeneous vectors of weight $\omega_3$ and $\omega_1+\omega_8$ respectively. It remains to show that $X_\gamma$ kills both vectors for all $\gamma\in R^+$. The computations that show they are killed by $X_\gamma$ for all $\gamma\in R^+$ are postponed to Appendix~\ref{app:lem46}.
\end{proof}
Using these highest weight vectors, we can compute the eigenvalues of $\Gamma$ for $V(\omega_3)$ and $V(\omega_1+\omega_8)$.
\begin{lemma}\leavevmode
    \begin{enumerate}
        \item $\Gamma(T) = 0 $ for all $T\in V(\omega_3)\subset \mathcal{L}(V(\omega_1))$,
        \item $\Gamma(T) = -9T$ for all $T\in V(\omega_1+\omega_8)\subset \mathcal{L}(V(\omega_1))$
    \end{enumerate}
\end{lemma}
\begin{proof}
    Clearly, it suffices to compute the action of $\Gamma$ on $v_{\omega_3}$ and $v_{\omega_1+\omega_8}$ from the previous lemma.

    Let $\lambda_{\omega_3}$ (resp.\@ $\lambda_{\omega_1+\omega_8}$) denote the eigenvalue of $\Gamma$ on $V(\omega_3)$ (resp.\@ $V(\omega_1+\omega_8)$).

    Set $\xi = S(X_{\tilde{\alpha}}X_\beta)$ and $\eta = S([\theta X_{\alpha_1}, X_\beta]X_{\tilde{\alpha}})$ and let $\overline{\xi},\overline{\eta}$ denote their respective $\theta$-conjugates. We have 
    \[ \frac{1}{2}[U_\xi,U_\eta] = \Gamma(Q(\xi,\eta)) = \lambda_{\omega_3}Q(\xi,\eta), \]
    by \cref{lem:GmQ}.
    In particular, we have 
    \[-\Tr\left(\tfrac{1}{2}[U_{\xi},U_{\eta}]Q(\overline{\xi},\overline{\eta})\right) = -\lambda_{\omega_3}\Tr(Q(\xi,\eta),Q(\overline{\xi},\overline{\eta})).\]
    Expanding both sides gives
    \[\varphi(\xi\times \overline{\xi}), \eta\times\overline{\eta})-\varphi (\xi\times (\overline{\eta}),\eta\times (\overline{\xi}))= \lambda_{\omega_3}(\varphi(\xi,\overline{\xi})\varphi(\eta,\overline{\eta}) - \varphi(\xi,\overline{\eta})\varphi(\eta,\overline{\xi})). \]
    Hence, by translating this into the language of the multiplication on $A((\mathfrak{e}_8)_\mathbb{C})$:
    \[\lambda_{\omega_3}+1 = \frac{\tau((\xi\overline{\xi})(\eta\overline{\eta})) - \tau((\xi\overline{\eta})(\eta\overline{\xi}))}{\tau(\xi\overline{\xi})\tau(\eta\overline{\eta}) - \tau(\xi\overline{\eta})\tau(\eta\overline{\xi})}.\]

    The computations give (using the linearized product rule \eqref{eq:multformula})
    \begin{multline*}
        \tau((\xi\overline{\xi})(\eta\overline{\eta})) = \frac{9}{128}\ell|\beta|^2\text{, where } \ell = \frac{h^\vee+1}{d_G} = \frac{31}{248}= \frac{1}{8}\\
        \tau((\xi\overline{\eta})(\eta\overline{\xi})) = \frac{7\ell|\beta|^2}{128}, \tau(\xi\overline{\xi}) = \frac{\ell}{2}, \tau(\eta\overline{\eta})= \frac{\ell|\beta|^2}{4}\\
        \text{and } \tau(\xi\overline{\eta})=\tau(\eta\overline{\xi})=0.
    \end{multline*}
    Consequently, $\lambda_{\omega_3} + 1 = \frac{\ell|\beta|^2}{64}\frac{8}{\ell^2|\beta|^2} = \frac{1}{8\ell} = 1 $, so $\lambda_{\omega_3}=0$.

    For the second claim, recall that $v_{\omega_1+\omega_8} = 2Q(\xi,\eta) + \sum_{\gamma\in C^+}Q(\xi_\gamma,\eta_\gamma)$ with $\xi =S(X_\beta X_{\tilde{\alpha}})$, $\eta =S(H_\beta X_{\tilde{\alpha}}) $, and $\xi_\gamma = S(X_\gamma,X_{\tilde{\alpha}})$, $\eta_\gamma =S([\theta X_\gamma, X_\beta],X_{\tilde{\alpha}}) $.
    Using the same procedure as above, we get:
    \[\lambda_{\omega_1+\omega_8} +1 = \frac{\tau((\xi\overline{\xi})(\eta\overline{\eta})) - \tau((\xi\overline{\eta})(\eta\overline{\xi}))+\frac{1}{2}\sum_{\gamma\in C^+}[\tau((\xi_\gamma\overline{\xi})(\eta_\gamma\overline{\eta})) - \tau((\xi_\gamma\overline{\eta})(\eta_\gamma \overline{\xi}))]}{\tau(\xi\overline{\xi})\tau(\eta\overline{\eta}) - \tau(\xi\overline{\eta})\tau(\eta\overline{\xi})}.\]
    Computing each of these terms in turn give:
    \begin{multline*}
        \tau((\xi\overline{\xi}))\tau(\eta\overline{\eta}) - \tau((\xi\overline{\eta}))\tau(\eta\overline{\xi}) = \frac{1}{4}\ell^2|\beta|^2
        \text{ and }\tau((\xi\overline{\xi})(\eta\overline{\eta})) =\tau((\xi\overline{\eta})(\eta\overline{\xi})) = \frac{1}{8}\ell|\beta|^2 .
    \end{multline*}
    Moreover, for all $\gamma\in C^+$ we have
   
    \[\tau((\xi_\gamma\overline{\xi})(\eta_\gamma\overline{\eta})) )- \tau((\xi_\gamma\overline{\eta})(\eta_\gamma \overline{\xi}))= -\frac{1}{64}\ell|\beta|^2.\]
    Since $|C^+|=32$, we conclude
    \[\lambda_{\omega_1+\omega_8}+1 = -\frac{1}{\ell}= -8. \qedhere\]
\end{proof}
The last eigenvalue for $\Gamma$, $\lambda_{\omega_7}$, can be computed indirectly based on the following observation.
\begin{proposition}\label{prop:trGm}
    On $\mathcal{L}(V(\omega_1))$, the operator $\Gamma$ satisfies
    \begin{enumerate}
        \item $\Tr(\Gamma) = -441d_V$,
        \item $\Tr(\Gamma^2) = 441\cdot 585d_V$,
    \end{enumerate}
    where $d_V = \dim(V(\omega_1)) = 3875$.
\end{proposition}
\begin{proof}
    We choose a $\varphi$-orthonormal basis ${\{e_k\}}_k$ of $V(\omega_1)$. Set $Q_{ij}= Q(e_i,e_j)$. We can verify that the set ${\{\sqrt{2}Q_{ij}\}}_{i<j}$ is an orthonormal basis of $\mathcal{L}(V(\omega_1))$ relative to the inner product $\langle T_1,T_2 \rangle = -\Tr(T_1T_2)$. This implies that 
    \begin{multline*}
        \Tr(\Gamma) = \sum_{i<j} \langle \Gamma(\sqrt2Q_{ij}),\sqrt2Q_{ij}\rangle = 2\sum_{i<j}\langle \Gamma(Q_{ij}),Q_{ij} \rangle\\
        =-\frac{1}{2}\sum_i\sum_j\Tr([U_{e_i},U_{e_j}]Q(e_i,e_j))\\
        =-\frac{1}{2}\sum_{i,j} \varphi(e_i\times e_j, e_i\times e_j)+\frac{1}{2}\sum_{i,j} \varphi(e_i\times e_i, e_j \times e_j)
    \end{multline*}
    Now observe that $\sum_i e_i\times e_i$ is an  $E_8$-invariant vector of $V(\omega_1)$, so it is equal to zero. Thus
    \[\Tr(\Gamma) = -\frac{1}{2}\sum_{i,j} \varphi((U_{e_i})^2e_j,e_j) =-\frac{1}{2}\sum_i \Tr((U_{e_i})^2)  = -441d_V \]
    by \cref{lem:trU}.

    Now we compute $\Tr(\Gamma^2)$ by the same methods:
    \begin{multline*}
        \Tr(\Gamma^2) = -\sum_{i,j} \Tr((\Gamma(Q_{ij})^2) 
        = -\frac{1}{4}\sum_{i,j}\Tr([U_{e_i},U_{e_j}]^2)\\
        =-\frac{1}{2}\sum_{i,j} \Tr(U_{e_i}U_{e_j}U_{e_i} U_{e_j})+\frac{1}{2}\Tr({(\sum_i{(U_{e_i})}^2)}^2)
    \end{multline*}
    We can use the linearized version of \cref{lem:trU} to show $\sum_iU_{e_i}U_xU_{e_i} = 297U_x$. Indeed, we have
    \begin{multline*}
        \varphi(\Gamma(U_x)u,v) = \sum_i \varphi(U_{e_i}U_xU_{e_i}u,v) = \sum_i \varphi(U_x(u\times e_i), v\times e_i) \\
        = \sum_i \varphi((U_vU_xU_u)(e_i),e_i) = \Tr(U_vU_xU_u) = b\varphi(U_x(u),v).
    \end{multline*}
    Since this holds for all $u,v\in V$ and $\varphi$ is non-degenerate, $\Gamma(U_x) = bU_x$. In addition, we have $\sum (U_{e_i})^2=882\mathrm{id}_V$ by \cref{lem:trU} and the fact that $\sum(U_{e_i})^2$ is $E_8$-invariant.

    As a consequence, we have the second part of the proposition.
\end{proof}
\begin{corollary}
 \[\lambda_{\omega_7} = 171.\]    
\end{corollary}
\begin{proof}
    This can be computed by using the value found for $\Tr(\Gamma)$ in the previous proposition.
\end{proof}
\begin{remark}
    The reader may verify that the expression for $\Tr(\Gamma^2)$ given in \cref{prop:trGm} is consistent with the given eigenvalues for $\Gamma$.
\end{remark}

\subsection{The eigenvalues of $\Omega$ on $\mathcal{L}(V(\omega_1))$}
As will become clear in \cref{sec:nortone8}, we will need the operator $\Omega$ to estimate the weights of different components in decomposition~\eqref{eq:eltdecomp}. First let us restate a slightly weaker version of \cite[Lemma 2.9]{chayet2020class}.
\begin{lemma}[{\cite[Lemma~2.9]{chayet2020class}}]\label{lem:cg29}
    Let $(\pi,V)$ be an irreducible representation of a real compact simple Lie algebra $\mathfrak{g}$ with dominant weight $\Lambda$ and let ${\{X_k\}}_k$ be a $K$-orthonormal basis of $\mathfrak{g}_\C$. Then \begin{enumerate}
        \item $\Delta  = \sum_k \pi(X_k)^2 = \mu_{\Lambda}I$ where $\mu_\Lambda = |\Lambda|^2 + 2(\Lambda,\delta)$,
        \item $\Tr(\pi(X)^2) =c_\pi K(X,X)$ where $c_\pi = \frac{\mu_{\Lambda}d_\pi}{d_G}$.
    \end{enumerate} 
\end{lemma}
Now, if $\mathcal{L}_\Lambda$ is an irreducible component of $\mathcal{L}(V(\omega_1))$ of highest weight $\Lambda\in \{\omega_8,\omega_7,\omega_1+\omega_8, \omega_3\}$, then the eigenvalue of $\Omega$ on $\mathcal{L}_\Lambda$ easily follows from the action of the Casimir $\Delta$. The Casimir element on $\mathcal{L}_\Lambda$ is
\[\Delta(T) = \sum_k [\pi(X_k),[\pi(X_k),T]],\quad T\in \mathcal{L}_\Lambda\subseteq \mathcal{L}(V(\omega_1))\] Expanding gives 
\[\Delta(T)=\mu_\Lambda T= \sum_k\pi(X_k)^2T + \sum T\pi(X_k)^2 - 2\Omega(T).\]
Hence
\[\mu_\Lambda T = 2\mu_{\omega_1}T-2\Omega(T),\]
resulting in the following table:
\begin{table}[h]
    \centering
    \begin{tabular}{c ||c|c|c|c}
         Component of $\mathcal{L}(V(\omega_1))$& $V(\omega_8)$    & $V(\omega_7)$ & $V(\omega_1+\omega_8)$ & $V(\omega_3)$  \\
         \hline
         \hline
         Dimension &248&30380&779247&6696000\\
         Eigenvalue of $(\Gamma+I)$& 442 & 172 &-8&1 \\
         Eigenvalue of $30\Omega$ & 33 &18 & 8 &-1
    \end{tabular}
    \vspace{1em}
    \caption{The description of the intertwining operators $\Gamma$ and $\Omega$.}\label{tab:GmOm}
\end{table}
\section{Norton's inequality for exceptional $A(\mathfrak{g})$}\label{sec:nortone8}
Given $Q(x,y)\in \mathcal{L}(V(\omega_1))$, the decomposition \eqref{eq:repdecomp} along with the eigenvalue data for $(\Gamma+I)$ gives
\begin{multline*}
    \langle (\Gamma+I)(Q(x,y)), Q(x,y) \rangle = 442|D(x,y)|^2+172|E_2(x,y)|^2-8|E_3(x,y)|^2+|E_4(x,y)|^2.
\end{multline*}
As it stands, no conclusion concerning the positivity of the above expression can be drawn, on account of the negative term $-8|E_3(x,y)|^2$. The operator $\Omega$ will turn out to give us a handle on this term.
\begin{lemma}
    The action of $\Omega$ on $\mathcal{L}(V(\omega_1))$ satisfies
    \begin{enumerate}
        \item $\Omega(Q(x,y)) = \frac{c_\pi}{2}(D(x,\cdot)y-D(y,\cdot)x)$ where $D(x,y)=\mathrm{Proj}_{V(\omega_8)}(Q(x,y))$.
        \item $\langle \Omega(Q(x,y)), Q(x,y) \rangle = \frac{25}{2}|D(x,y)|^2$. 
    \end{enumerate}
\end{lemma}
\begin{proof}
    For arbitrary $u,v\in V(\omega_1)$ we have 
    \begin{multline*}
        \varphi(\Omega(Q(x,y))u,v) = \sum_k \varphi(\pi(X_k)Q(x,y)\pi(X_k)u,v)  = - \sum_k \varphi(Q(x,y)\pi(X_k)u,\pi(X_k)v)\\
        =-\frac{1}{2}\sum_k [\varphi(y,\pi(X_k)u)\varphi(x,\pi(X_k)v) - \varphi(x,\pi(X_k)u)\varphi(y,\pi(X_k)v)] \\
        = \frac{1}{2}\sum_k[ \Tr(\pi(X_k)Q(x,u))\Tr(\pi(X_k)Q(y,v)) -  \Tr(\pi(X_k)Q(x,v))\Tr(\pi(X_k)Q(y,u)) ]
    \end{multline*}
    Note that $\pi(X_k)\in V(\omega_8)$ is orthogonal to 
    $V(\omega_7)\oplus V(\omega_1+\omega_8)\oplus V(\omega_3)$ with respect to the trace form, so
    \begin{multline*}
        \varphi(\Omega(Q(x,y))u,v) \\= \frac{1}{2}\sum_k[\Tr(\pi(X_k)D(x,u))\Tr(\pi(X_k)D(y,v)) -  \Tr(\pi(X_k)D(x,v))\Tr(\pi(X_k)D(y,u))  ].
    \end{multline*}
    From \cref{lem:cg29}, we have
    \begin{multline*}
        \varphi(\Omega(Q(x,y))u,v) \\= 
            \frac{1}{2}{c_\pi}^2\sum_k \begin{split} [K(X_k,\pi^{-1}(D(x,u)))K(X_k,\pi^{-1}(D(y,v))) \\- K(X_k,\pi^{-1}(D(x,v)))K(X_k,\pi^{-1}(D(y,u)))] 
        \end{split}\\
        = \frac{{c_\pi}^2}{2}[ K(\pi^{-1}(D(x,u)),\pi^{-1}(D(y,v))) - K(\pi^{-1}(D(x,v)),\pi^{-1}(D(y,u))) ]\\
        = \frac{{c_\pi}}{2}[ \Tr(D(x,u)D(y,v)) - \Tr(D(x,v)D(y,u)) ] \\
        =   \frac{{c_\pi}}{2}[ \Tr(D(x,u)Q(y,v)) - \Tr(Q(x,v)D(y,u)) ] \\
        = \frac{{c_\pi}}{2}[ \varphi(D(x,u)y,v) - \varphi(D(y,u)x,v) ] \\ = \frac{{c_\pi}}{2} \varphi([D(x,\cdot)y - D(y,\cdot)x]u,v),   
    \end{multline*}
    whence the first claim. The second claim follows directly from the first.
\end{proof}
\begin{remark}
    The previous lemma actually shows a linear relation between the norms $|D(x,y)|^2$, $|E_2(x,y)|^2$, $|E_3(x,y)|^2$ and $|E_4(x,y)|^2$. The conceptual reason for this relation lies in the nature of invariant bilinear forms on $\bigwedge^2V(\omega_1)$. Such invariant bilinear forms are invariant vectors of $\mathrm{S}^2(\bigwedge^2(V(\omega_1))) \cong \bigwedge^4V(\omega_1)\oplus \mathrm{S}^{2,2}(V(\omega_1))$, where $\mathrm{S}^{2,2}(V(\omega_1))$ are the $4$-tensors satisfying the algebraic Bianchi identity. 
    
    It turns out there is a $4$-dimensional space of invariant elements in \linebreak$\mathrm{S}^2(\bigwedge^2(V(\omega_1)))$, with a $3$-dimensional intersection with $\mathrm{S}^{2,2}(V(\omega_1))$. Furthermore, the norms squared $|D(x,y)|^2$, $|E_2(x,y)|^2$, $|E_3(x,y)|^2$ and $|E_4(x,y)|^2$ are $\mathrm{S}^{2,2}(V(\omega_1))$-invariants, so there has to exist some linear relation.
\end{remark}
We can now state one of our main results.
\begin{proposition}\label{prop:e8norton}
    Let $\mathfrak{e}_8$ be a compact real form of a simple complex Lie algebra of type $E_8$, then $A(\mathfrak{e}_8)$ satisfies the Norton inequality \eqref{eq:norton}.
\end{proposition}
\begin{proof}
    As stated in \cref{prop:nortonGm}, it is enough to show that
    \[\langle(\Gamma+I)Q(x,y),Q(x,y) \rangle \geq 0 \text{ for all } x,y\in V(\omega_1).\]
    In the course of the proof, we will write $Q$ as a shorthand for $Q(x,y)$ and $Q= D+E_2+E_3+E_4$ as in \eqref{eq:eltdecomp}. We have, using \cref{tab:GmOm},
    \begin{multline*}
        \langle (\Gamma+I)Q,Q\rangle = \langle(\Gamma+I+30\Omega)Q,Q\rangle - 30 \langle \Omega(Q),Q\rangle \\
        = 475|D|^2 + 190|E_2|^2 - 30\cdot \frac{25}{2}|D|^2 \geq 0 \qedhere
    \end{multline*}
\end{proof}
We can extend the conclusion of \cref{prop:e8norton} to so-called subalgebras of \emph{Dynkin index $1$} in $\mathfrak{e}_8$. The concept of a Dynkin index was introduced by Dynkin in \cite{D55}, as a simple invariant of representations of Lie algebras. 

Briefly, an embedding of simple Lie algebras $\mathfrak{g}_1\subseteq \mathfrak{g}_2$ is of Dynkin index $1$ precisely when $K_2(X_1,X_2) = \frac{h^\vee_2}{h^\vee_1}K_1(X_1,X_2)$ for all $X_1,X_2\in \mathfrak{g}_1$, where $h^\vee_i$ resp.\@ $K_i$ is the dual Coxeter number resp.\@ Killing form of $\mathfrak{g}_i$. In particular, if $\mathfrak{g}_1\subseteq \mathfrak{g}_2$ maps long root vectors of $\mathfrak{g}_1$ to long root vectors of $
\mathfrak{g}_2$, it is of Dynkin index $1$. It turns out the converse is true as well.
\begin{theorem}[{\cite[Theorem 2.4]{D55}}]\label{thm:dynkin}
    If $\mathfrak{g}_1\subseteq \mathfrak{g}_2$ is an embedding of split simple Lie algebras of Dynkin index $1$, then the root vectors of $\mathfrak{g}_1$ corresponding to long roots are root vectors in $\mathfrak{g}_2$. 
\end{theorem}
In our setting, Dynkin index one embbedings provide embeddings of Chayet--Garibaldi algebras. 
\begin{lemma}\label{lem:heredity}
    Suppose $\mathfrak{g}_1 \subseteq \mathfrak{g}_2$ is an embedding of simple Lie algebras of Dynkin index $1$. Then it induces an embedding of algebras $\iota \colon A(\mathfrak{g}_1)\hookrightarrow A(\mathfrak{g}_2)$ by the assignment
    $\iota(S_1(X_1X_2)) =\frac{h^\vee_1}{h^\vee_2}S_2(X_1X_2)$. Moreover, $\tau_2\circ \iota= \nu \tau_1$ for some $
    \nu>0$.
\end{lemma}
\begin{proof}
    We may assume $\mathfrak{g}_1,\mathfrak{g}_2$ to be split by extending the base field if necessary.
    We claim that the map $\iota$ is well-defined. Note that $\iota$ is $\mathfrak{g}_1$-equivariant, and that $\ker(S_1)$ is generated by $X_{\tilde{\alpha}}X_{\tilde{\alpha}}$ as a $\mathfrak{g}_1$-module, where $\tilde{\alpha}$ is the highest root of $\mathfrak{g}_1$ (\cite[Proposition~7.2]{chayet2020class}). Hence, showing that $S_2(X_{\tilde{\alpha}}X_{\tilde{\alpha}})$ is zero is sufficient to prove our claim.
    By \cref{thm:dynkin} however, $X_{\tilde{\alpha}}$ is a root vector corresponding to a long root in $\mathfrak{g}_2$, so $S_2(X_{\tilde{\alpha}}X_{\tilde{\alpha}})$ is zero by \cite[Lemma~3.6(2)]{chayet2020class}.

    The map $\iota$ is clearly injective as well. Indeed, regarding $A(\mathfrak{g}_i)$ as operators on $\mathfrak{g}_i$ we have $\iota (S_1(X_1X_2))|_{\mathfrak{g}_1} =  S_1(X_1X_2)$, by the definition of $S_i$ \eqref{eq:defS} and the fact that $K_2 = \frac{h^\vee_2}{h^{\vee}_1}K_1$.

    It remains to show that $\iota$ is an embedding of algebras, i.e. that the multiplication is preserved. This is done by comparing \eqref{eq:multformula} for the $\mathfrak{g}_i$:
    \begin{multline*}
        \iota(S_1(XX) \diamond S_1(YY)) = \frac{h^\vee_1}{h^\vee_2}(h^\vee_1 S_2(\operatorname{ad}(X)^2 Y,Y)+h^\vee_1 S_2(\operatorname{ad}(Y)^2X,X) \\+ h^\vee_1 S_2([X,Y],[X,Y]) + K_1(X,Y)S_2(X,Y) )
        \\= \left(\frac{h^\vee_1}{h^\vee_2}\right)^2 (  h^\vee_2 S_2(\operatorname{ad}(X)^2 Y,Y)+h^\vee_2 S_2(\operatorname{ad}(Y)^2X,X) \\+ h^\vee_2 S_2([X,Y],[X,Y]) + K_2(X,Y)S_2(X,Y) )
        \\=  \iota(S_1(XX))\diamond  \iota(S_1(YY)).
    \end{multline*}
    
    The last claim can now be computed similarly by using \cite[Example~5.1]{chayet2020class}.
\end{proof}

We can use this to show that any Chayet--Garibaldi algebra of compact exceptional type satisfies the Norton inequality. 
\begin{proposition}\label{prop:nortonexceptional}
    Let $\mathfrak{g}$ be a compact real Lie algebra of exceptional type (i.e.\@ $G_2$, $F_4$, $E_6$, $E_7$, or $E_8$). Then $A(\mathfrak{g})$ satisfies the Norton inequality \eqref{eq:norton}.
\end{proposition}
\begin{proof}
    The series of embeddings of compact Lie algebras $\mathfrak{g}_2\subseteq \mathfrak{f}_4\subseteq \mathfrak{e}_6\subseteq\mathfrak{e}_7 \subseteq \mathfrak{e}_8$ is a series of Dynkin index one embeddings (\cite[p.\@ 192]{D55}), hence we can use \cref{lem:heredity} to show the claim.
\end{proof}

\part{A model for $\mathrm{SO}_n$ }

The methods used in \cref{part:e8} could in principle be used to gather data about the Norton inequality in classical types, but the analysis becomes much more complicated. For example, the representation $\mathcal{L}(V)$ is then no longer multiplicity free. We managed to obtain a complete description for $\Gamma$ and $\Omega$ for orthogonal groups. Unfortunately, the technique is extremely laborious and does not provide a solution for $\mathfrak{so}_n$  with $n> 20$.

Instead, we provide a more explicit model of $A(\mathfrak{so}_n)$, and show that the Norton inequality holds for $n\leq 20$ by explicitly expressing the left-hand side of \eqref{eq:norton} as a sum of squares. Moreover, the explicit model allows for the construction of easy examples where $\eqref{eq:norton}$ does not hold.

\section{A model for $A(\mathfrak{so}(n))$}\label{sec:somodel}

In this section, we will provide an explicit model of $A(\mathfrak{so}_n)$, built from the natural representation of $\mathfrak{so}_n$. 

\begin{remark}
    In what follows, we will make use of character computations for Lie algebras of type $B$ and $D$. It is important to observe that while these are infinite series, the representation theory of simple Lie algebras stabilizes as the rank grows. The fact that this stabilizes can be seen most readily from the combinatorics of Young tableaux as in \cite{young}. Specifically, all multiplicities follow from \cite[Corollary 2.5.3]{young} once the rank of the Lie algebra is greater than or equal to $8$.
\end{remark}

Let $G = \Dn$ be a group of type $B$ or $D$ over an arbitrary field $k$ with $\operatorname{char} k \geq \binom{\dim(G)+1}{2}/\mathrm{rank}(G)$ (note that this is precisely the bound in \cite[Proposition~7.2]{chayet2020class}). To avoid low rank subtleties, we assume for now that $\dim(V) \geq 16$.

By computing characters\footnote{This can alternatively be deduced by the fact that $\mathrm{Lie}(G) \cong \bigwedge^2V$ as a representation of $G$.}, we can see that as a representation, we have 
\begin{equation}\label{eq:orthdecomp}
    A(\Dn) \cong \mathrm{S}^2V \oplus \bigwedge\nolimits^4 V,
\end{equation}
which can be further decomposed as follows into irreducible representations of $\Dn$:
\begin{equation}
    A(\Dn) \cong k \oplus W \oplus \bigwedge\nolimits^4 V,
\end{equation}
with $W = \{ \sum_i a_ib_i \in \mathrm{S}^2V \mid \sum_i\langle a_i,b_i\rangle =0\}$. Similarly to \eqref{eq:symmP}, we have a $G$-equivariant isomorphism $\mathrm{S}^2V \cong \mathcal{H}(V)$, so we will interpret elements of $\mathrm{S}^2V$ and $W$ as operators on $V$.
To determine the multiplication, we can then determine the dimensions of the $\mathrm{Hom}$-spaces by computing characters:
\begin{align*}
    \dim \mathrm{Hom}(\mathrm{S}^2W, W)  =1, &
    \dim \mathrm{Hom}(\mathrm{S}^2W , \bigwedge\nolimits^4V)  =0,\\
    \dim \mathrm{Hom}(W\times \bigwedge\nolimits^4V , W)  =0, &
    \dim \mathrm{Hom}(W\times \bigwedge\nolimits^4V , \bigwedge\nolimits^4V)  =1,\\
    \dim \mathrm{Hom}(\mathrm{S}^2\left(\bigwedge\nolimits^4V\right) , W)  =1, &
    \dim \mathrm{Hom}(\mathrm{S}^2\left(\bigwedge\nolimits^4V\right) , \bigwedge\nolimits^4V)  =1.\\
\end{align*}
It is easy to find any of the non-trivial multiplications, but to do so, we need to first introduce some notation. Letting $l>0$ be a positive integer, then we define the map 
\begin{equation}\label{eq:Delta}
    \Delta\colon \mathrm{S}^2\left(\Lambda^l V\right) \to k
\end{equation}
by the assignment $\Delta(a_1\wedge \dots \wedge a_l, b_1\wedge \dots \wedge b_l) = \det\left({(\langle a_i,b_j\rangle)}_{1\leq i,j \leq l}\right)$.

With this map, it is easy to describe explicitly the Hom spaces involved.
\begin{lemma}\label{lem:mults}
   \begin{itemize}
       \item $\mathrm{Hom}(\mathrm{S}^2W, W) $ is spanned by the projection of the Jordan product $f \bullet g = \frac{f\circ g + g\circ f}{2}$. In terms of the symmetric square, this map is given by $ab\bullet cd = \frac{1}{4}(\langle a,c\rangle bd +\langle a,d\rangle bc +\langle b,c\rangle ad + \langle b,d\rangle ac)$.
       \item $\mathrm{Hom}(W\times \bigwedge\nolimits^4V, \bigwedge\nolimits^4V) $ is spanned by
        \begin{align*}
            \times_3 \colon W\times \bigwedge\nolimits^4V &\to \bigwedge\nolimits^4V \\
            (f, a_0\wedge a_1\wedge a_2\wedge a_3) &\mapsto 
            \sum_{i\in \mathbb{Z}/4\mathbb{Z}} (-1)^if(a_i)\wedge a_{i+1}\wedge a_{i+2} \wedge a_{i+3}.
        \end{align*}
    \item $\mathrm{Hom}(\mathrm{S}^2\left(\bigwedge\nolimits^4V\right),W) $ is spanned by the projection onto $W$ of \begin{multline*}
        \times_1 \colon \mathrm{S}^2\left(\bigwedge\nolimits^4V\right) \to \mathrm{S}^2V \colon 
        (a_0\wedge a_1\wedge a_2\wedge a_3,b_0\wedge b_1 \wedge b_2 \wedge b_3) \mapsto \\\sum_{{i,j\in \mathbb{Z}/4\mathbb{Z}}}(-1)^{i+j}\Delta(a_i\wedge a_{i+1} \wedge a_{i+2},b_j\wedge b_{j+1} \wedge b_{j+2})a_{i+3}b_{j+3}.
    \end{multline*}
       \item  $\mathrm{Hom}(\mathrm{S}^2\left(\bigwedge\nolimits^4V\right),\bigwedge\nolimits^4V) $ is spanned by \begin{multline*}
          \times_2\colon  \mathrm{S}^2\left(\bigwedge\nolimits^4V\right) \to \bigwedge\nolimits^4V \colon
           (a_1\wedge a_2\wedge a_3\wedge a_4,b_1\wedge b_2 \wedge b_3 \wedge b_4) \mapsto\\ \sum_{\sigma,\tau \in S_4} \mathrm{sgn}(\sigma)\mathrm{sgn}(\tau)\Delta(a_{\sigma(1)}\wedge a_{\sigma(2)},b_{\tau(1)}\wedge b_{\tau(2)})a_{\sigma(3)}\wedge a_{\sigma(4)}\wedge b_{\tau(3)}\wedge b_{\tau(4)}.
       \end{multline*}
   \end{itemize}
\end{lemma}
\begin{proof}
    It is easy to check that the listed multiplications are well-defined and non-zero. By computing characters, these necessarily span the Hom-spaces.
\end{proof}
Using these maps, we can completely describe the multiplication of $A(G)$. 
\begin{theorem}\label{thm:model}
    For $G=\mathrm{SO}(V,\langle,\rangle)$, the algebra $(A(G),\diamond)$ is isomorphic to $(\mathrm{S}^2V\oplus \bigwedge\nolimits^4V,*)$ with multiplication given by
    \begin{multline}
        (f+a_1\wedge a_2\wedge a_3 \wedge a_4)*(g+b_1\wedge b_2\wedge b_3 \wedge b_4) \\= f\bullet g + \frac{1}{4}\left(f \times_3 (b_1\wedge b_2\wedge b_3 \wedge b_4) + g \times_3 (a_1\wedge a_2\wedge a_3 \wedge a_4)\right)\\+(a_1\wedge a_2\wedge a_3 \wedge a_4)\times_1(b_1\wedge b_2\wedge b_3 \wedge b_4) -\frac{1}{32} (a_1\wedge a_2\wedge a_3 \wedge a_4)\times_2(b_1\wedge b_2\wedge b_3 \wedge b_4)
    \end{multline}
\end{theorem}
\begin{proof}
    Suppose first $\dim V\geq 16$. We will first explicitly describe the isomorphism $A(G) \to \mathrm{S}^2V \oplus \bigwedge^4 V$. To do so, we use the description $\mathrm{Lie}(G) = \bigwedge^2V$. Then there are two $G$-equivariant maps \begin{align*}
        \pi_1 \colon \mathrm{S^2}\mathrm{Lie}(G) &\to \mathrm{S}^2V\\
        (u\wedge v,x\wedge y) &\mapsto -2h^\vee Q(u,v) \bullet Q(x,y),
        \intertext{and}
        \pi_2 \colon \mathrm{S^2}\mathrm{Lie}(G) &\to \bigwedge\nolimits^4V\\
        (u\wedge v,x\wedge y) &\mapsto h^\vee u\wedge v\wedge x\wedge y,
    \end{align*} 
    which factors through $S\colon \mathrm{S^2}\mathrm{Lie}(G) \to A(G)$ by \eqref{eq:orthdecomp}. Hence the map $\pi = (\pi_1+\pi_2)\colon A(G) \to \mathrm{S}^2V \oplus \bigwedge^4V$ defines a $G$-equivariant isomorphism. We will write $*$ for $\pi\circ \diamond \circ (\pi^{-1}\otimes \pi^{-1})$ for the multiplication on the codomain.

    By \cref{lem:mults}, the multiplication $*$ has to be of the form
    \begin{multline}
        (f+a_1\wedge a_2\wedge a_3 \wedge a_4)*(g+b_1\wedge b_2\wedge b_3 \wedge b_4) \\= \lambda_0 f\bullet g + \lambda_1\left(f \times_3 (b_1\wedge b_2\wedge b_3 \wedge b_4) + g \times_3 (a_1\wedge a_2\wedge a_3 \wedge a_4)\right)\\+\lambda_2(a_1\wedge a_2\wedge a_3 \wedge a_4)\times_1(b_1\wedge b_2\wedge b_3 \wedge b_4) + \lambda_3 (a_1\wedge a_2\wedge a_3 \wedge a_4)\times_2(b_1\wedge b_2\wedge b_3 \wedge b_4) \\
        +\lambda_4 \Tr(f\circ g) + \lambda_5 \Delta(a_1\wedge a_2\wedge a_3\wedge a_4,b_1\wedge b_2 \wedge b_3 \wedge b_4).
    \end{multline}
    To compute these, we can extend scalars to an algebraic closure $\bar{k}$ and suppose that $\{e_1,\dots, e_6\}\subseteq V$ is an orthonormal set with respect to $\langle,\rangle$. For $i,j\in \{1,\dots,6\}$, set $X_{ij} = e_i\wedge e_j \in \mathrm{Lie}(G)$.
    The scalars $\lambda_i$, $i=0,\dots,5$ can be computed by evaluating the products \begin{multline*}
        \pi(S({X_{12}}^2)\diamond S({X_{13}}^2) )\text{, } \pi(S({X_{12}}^2)\diamond S(X_{13}X_{45}) )\text{, } \pi(S(X_{12}X_{34})\diamond S(X_{13}X_{24}) )\text{, }\\\text{and }\pi(S(X_{13}X_{24})\diamond S(X_{15}X_{26}) ).
    \end{multline*}
    These are four routine computations, and we will do the last two to show the process. The third evaluation gives
    \begin{multline*}
        (h^\vee)^2 e_1\wedge e_2 \wedge e_3 \wedge e_4 * e_1\wedge e_3 \wedge e_2 \wedge e_4 = \pi(S(X_{12}X_{34})\diamond S(X_{13}X_{24}) ) \\= \frac{h^\vee}{2}\pi\left(\begin{split}
            S([X_{12},[X_{34},X_{13}]]X_{24}) + S(X_{13}[X_{12},[X_{34},X_{24}]]) \\+ S([X_{13},[X_{24},X_{12}]]X_{34})+ S(X_{12}[X_{13},[X_{24},X_{34}]]) \\+ S([X_{12},X_{24}][X_{34},X_{13}])+S([X_{12},X_{13}][X_{34},X_{24}])
        \end{split}\right) \\
        = \frac{h^\vee}{2}\pi\left(\begin{split}
            S({X_{24}}^2) + S({X_{13}}^2) + S({X_{34}}^2) \\+ S({X_{12}}^2) -S({X_{14}}^2)-S({X_{23}}^2)
        \end{split}\right)\\
        = -(h^\vee)^2(e_1e_1+e_2e_2+e_3e_3+e_4e_4) =  (h^\vee)^2e_1\wedge e_2 \wedge e_3 \wedge e_4 \times_1 e_1\wedge e_3 \wedge e_2 \wedge e_4,
    \end{multline*}
    showing that $\lambda_5=0$ and $\lambda_2=1$. The last of the four evaluations gives
    \begin{multline*}
        (h^\vee)^2 e_1\wedge e_3 \wedge e_2 \wedge e_4 * e_1\wedge e_5 \wedge e_2 \wedge e_6 = \pi(S(X_{13}X_{24})\diamond S(X_{15}X_{26}) ) \\= \frac{h^{\vee}}{2}\pi\left(S([X_{13},X_{15}][X_{24},X_{26}])\right) = \frac{h^{\vee}}{2}\pi\left(S(X_{35}X_{46})\right) \\ =\frac{(h^{\vee})^2}{2}(e_3\wedge e_5 \wedge e_4\wedge e_6) = -\frac{(h^{\vee})^2}{32}e_1\wedge e_3 \wedge e_2 \wedge e_4 \times_2 e_1\wedge e_5 \wedge e_2 \wedge e_6,
    \end{multline*}
    showing that $\lambda_3=-\frac{1}{32}$. The remaining two cases follow similarly.

    Lastly, to deal with the case $\dim V < 16$, one can use \cref{lem:heredity} to prove they satisfy the same multiplication rules.
\end{proof}
\begin{remark}\label{rem:compactbasis}
Given an orthonormal basis ${\{e_k\}}_k$ of $(V,\langle,\rangle)$, we can describe a convenient basis of $A(G)$. Setting 
\begin{align*}
    p_i &= e_ie_i \in \mathrm{S}^2V, \\
    \eta_{\{ij\}} &= 2e_ie_j \in \mathrm{S}^2V,\\
    \xi_{\{ijkl\}} &= e_i\wedge e_j \wedge e_k \wedge e_l \in \bigwedge\nolimits^4 V,
\end{align*}
for $i<j<k<l \in \{1,\dots,n\}$ four different elements.
 This basis is easy to compute with. We have
\begin{align*}
    &p_i*p_j = \delta_{ij}p_i, 
    &&\eta_A*\eta_B  =\begin{cases}
        \sum_{i\in A} p_i &\text{if } A=B\\
        \frac{1}{2}\eta_{A\Delta B} &\text{if } |A\Delta B|=2\\
        0 &\text{else}        
    \end{cases},\\
    &p_i * \xi_{C} = \frac{1}{4}\delta_{i\in C}\xi_{C}, 
    &&\eta_{A}*\xi_{C} = \begin{cases}
        \sigma(A,C) \frac{1}{4}\xi_{A\Delta C} &\text{if } |A\Delta C| =4\\
        0 &\text{else}
    \end{cases}, \\
    &p_i*\eta_{A} = \frac{1}{2}\delta_{i\in A}\eta_{A},
    &&\xi_{C}*\xi_D = \begin{cases}
        \sum_{i\in C} p_i &\text{if }  C=D \\
        \sigma(C,D) \frac{1}{2}\eta_{C\Delta D} &\text{if } |C\Delta D|=2 \\
        \sigma(C,D)\frac{1}{2}\xi_{C\Delta D} &\text{if } |C\Delta D|=4 \\
        0 &\text{else}
    \end{cases},
\end{align*}
for certain $\sigma(A,C),\sigma(C,D)\in \{\pm1\}$ for all  $i,j\in \{1,\dots,n\}$, $A,B\in \binom{[n]}{2}$, and $C,D\in\binom{[n]}{4}$.
\end{remark}

\section{The automorphism group of $A(\mathfrak{so}(n))$}
As an aside, using the model described in the previous subsection, it is easy to describe the automorphism group of $A(\mathfrak{so}(n))$. We will use the notation $[n]\coloneqq \{1,\dots ,n\}$ for the letters $1$ through $n$.
\begin{proposition}\label{prop:derso}
    The derivation algebra $\mathrm{Der}(A(G))$ is equal to $\mathrm{Lie}(G)$.
\end{proposition}
\begin{proof}
    We can assume the field of scalars is algebraically closed, and hence we have a basis as in \cref{rem:compactbasis}. First observe that $\mathrm{S}^2V$ is a subalgebra of $A(G)$. We will prove that it is stable under the action of $\mathrm{Der}(A(G))$. Let $D\in \mathrm{Der}(A)$. Then, for $i\in [n]$, we have $p_iD(p_i) = \frac{1}{2}D(p_i)$ by applying the Leibniz rule. By the multiplication rules in \cref{rem:compactbasis}, this means $D(p_i)\in \mathrm{S}^2V$. 
    
    For $A\in \binom{[n]}{2}$, let $D(\eta_A) = v + \sum_{C\in\binom{[n]}{4}} \lambda_C\xi_C$ with $v\in \mathrm{S}^2V$. For $i\in A$, we have $D(\eta_Ap_i) = p_iD(\eta_A)+ \eta_AD(p_i)$. Hence,
    \begin{multline*}
        \eta_AD(p_i) = \frac{1}{2}D(\eta_{A}) - p_iv - \frac{1}{4}\sum_C \lambda_C\delta_{i \in C}\xi_C 
        = \frac{1}{2}v-p_iv +\sum_{C}\lambda_C(\frac{1}{2}-\frac{1}{4}\delta_{i\in C})\xi_C.
    \end{multline*}
    Since $D(p_i)\in \mathrm{S}^2V$, the left-hand side is contained in $\mathrm{S}^2V$, so the right-hand side is as well. This is only possible if $\lambda_C = 0$ for all $C$, and then $D(\eta_A)=v\in \mathrm{S}^2V$. We conclude that $\mathrm{S}^2V$ is a $\mathrm{Der}(A)$-stable subspace.

    The above implies that the restriction onto $\mathrm{S}^2V$ induces a map $\mathrm{Der}(A(G)) \to \mathrm{Der}(\mathcal{H}(V),\bullet)$, which is surjective since $\mathrm{Der}(\mathcal{H}(V),\bullet) \cong \mathrm{Lie}(G)$. We prove injectivity. Suppose $D|_{\mathrm{S}^2V}=0$ and let $C\in \binom{[n]}{4}$ be arbitrary. Then $\frac{1}{4}D(\xi_C) = D(p_i\xi_C) = p_iD(\xi_C)$ for all $i\in C$, so $D(\xi_C)$ is a mutual $\frac{1}{4}$-eigenvector for multiplication by $p_i$, $i\in C$. This implies $D(\xi_C)= \lambda\xi_C$ is a multiple of $\xi_C$. On the other hand,
    \[0= D(\xi_C^2) = 2\xi_CD(\xi_C) = 2\lambda \xi_C^2,\]
    which is only possible when $\lambda$ is zero. This proves the claim.
   \end{proof}
   \begin{corollary}\label{cor:autom}
       The identity component of $\mathrm{Aut}(A(G))$ is equal to $G/Z(G)$.
   \end{corollary}
   \begin{proof}
       Let $S$ be the identity component of $\mathrm{Aut}(A(G))$. Since $G/Z(G)$ is a connected subgroup of $\mathrm{Aut}(A(G))$, we have $G/Z(G)\leq S$. By \cref{prop:derso}, we also have $\mathrm{Lie}(S) = \mathrm{Lie}(G)$. Since $G/Z(G)$ is smooth, we have $\dim\mathrm{Lie}(G)=\dim{G/Z(G)} \leq \dim{S} \leq \dim\mathrm{Lie}(S) = \dim\mathrm{Lie}(G)$. Hence $\dim(G/Z(G))=\dim(S)$ and $S$ is smooth. However, since both $G/Z(G)$, $S$ are connected, this is only possible when $G/Z(G)=S$.
   \end{proof}

\section{Norton's inequality for orthogonal groups}

Using the model derived in \cref{sec:somodel}, we are able to provide an answer to the central question for compact orthogonal groups: We prove the Norton inequality for $A(\mathfrak{so}_n)$ if $n\leq 20$, but we exhibit a counterexample for $A(\mathfrak{so}_{21})$. The counterexample, found using Claude Opus, makes use of so-called \emph{Cartan $3$-forms}. It should be mentioned that Cartan $3$-forms appeared very recently in a similar context in \cite{foxcartan}.
\begin{definition}[Cartan $3$-form]
    Let $\mathfrak{g}$ be a semisimple Lie algebra. Its \emph{Cartan $3$-form} $\omega_\mathfrak{g}\in \bigwedge^3\mathfrak{g}$ is the exterior $3$-form associated\footnote{We implicitly identify $\mathfrak{g}$ and its dual through the nondegenerate Killing form $K_\mathfrak{g}$.} to the polynomial
    \[K_\mathfrak{g}([x,y],z),\qquad x,y,z\in \mathfrak{g}.\]
    Concretely, for a $K_\mathfrak{g}$-orthogonal basis $e_1,\dots e_{\dim \mathfrak{g}}$ of $\mathfrak{g}$ we have
    \[\omega_\mathfrak{g} = \sum_{1\leq i<j<k \leq \dim \mathfrak{g}} \omega_{ijk} e_i \wedge e_j \wedge e_k \]
    with 
    \[\omega_{ijk} = \frac{K_\mathfrak{g}([e_i,e_j],e_k)}{K_\mathfrak{g}(e_i,e_i)K_\mathfrak{g}(e_j,e_j)K_\mathfrak{g}(e_k,e_k)}.\]
\end{definition}
As a convention, we will extend the notation $\omega_{ijk}$ to all $i,j,k\in\{3,\dots,n\}$ (not necessarily increasing) so they are alternating in $i,j,k$. That is, $\omega_{\sigma(i)\sigma(j)\sigma(k)} = \mathrm{sgn}(\sigma)\omega_{ijk}$ for a permutation $\sigma\in \mathrm{Sym}(i,j,k)$. With that notation, we collect a few small facts about Cartan $3$-forms in the following lemma.
\begin{lemma}\label{lem:cartan}
    Let $\mathfrak{g}$ be a compact semisimple Lie algebra, and $e_1,\dots, e_{\dim \mathfrak{g}}$ a $(-K)$-orthonormal basis. Writing $\omega_\mathfrak{g} = \sum_{1\leq i<j<k \leq \dim \mathfrak{g}} \omega_{ijk} e_i \wedge e_j \wedge e_k$.  We have
    \begin{enumerate}
        \item $\sum_{i,j} \omega_{ijk}\omega_{ijl} = \delta_{k,l}$,
        \item $\sum_{l} \omega_{jkl}\omega_{ilm}+\omega_{kil}\omega_{jlm}+\omega_{ijl}\omega_{klm} =0$.  
    \end{enumerate}
\end{lemma}
\begin{proof}
    For the first item, recall that the quadratic Casimir operator (\cite[Chapter I, \S 3, no. 7, Proposition 12]{bou13}) $-\sum \mathrm{ad}(e_i)^2$ acts as the identity on $\mathfrak{g}$. Hence
    \[e_j=-\sum_{i}[e_i[e_i,e_j]] = -\sum_{i,k,l}\omega_{ijk}\omega_{ikl} e_l,\]
    whence the first item.

    The second item is a consequence of the Jacobi identity. Indeed,
    \[0=[e_i,[e_j,e_k]] + [e_j,[e_k,e_i]] + [e_k,[e_i,e_j]] = \sum_l (\omega_{jkl}\omega_{ilm}+ \omega_{kil}\omega_{jlm}+\omega_{ijl}\omega_{klm})e_m.\]
    Comparing coefficients gives the second item.
\end{proof}
We are now ready to study \cref{eq:norton} for Chayet--Garibaldi algebras of orthogonal type.
\begin{proposition}\label{prop:nortonso}
Norton's inequality \eqref{eq:norton} holds for $A(\mathfrak{so}_n)$ if and only if $n\leq 20$.
\end{proposition}
\begin{proof}
    The expression for $N(x,y)$ in $A(\mathfrak{so}_n)$ given in Appendix~\ref{app:sos} (\cref{eq:sos}) as a linear combination of squares has positive coefficients when $n\leq 20$, hence the Norton inequality holds in that case.

    For the other claim, we will also use the model from \cref{thm:model}. Let $e_1,e_2,\dots, e_n$ be an orthonormal basis of the natural representation of $\mathfrak{so}_n$ with $n\geq21$. Suppose $\mathfrak{g}$ is a compact semisimple Lie algebra of dimension $d\leq n-2$. Identifying a $-K$-orthonormal basis of $\mathfrak{g}$ and $e_3,\dots e_{d+2}$, we can write $\omega = \sum_{3\leq i < j<k \leq d+2 } \omega_{ijk}e_i\wedge e_j \wedge e_k$ for the Cartan form of $\mathfrak{g}$.  From now on, all sums over indices run over $\{3,\dots,d+2\}$. 
    
    Then $e_1\wedge\omega,e_2\wedge\omega$ are elements of $A( \mathfrak{so}_n)$. Moreover, we have
    	
    	\begin{equation}\label{eq:ab}
    		e_1\wedge \omega * e_2\wedge \omega = \sum_{i<j<k}\omega_{ijk}^2e_1e_2 + \frac12\sum_{i<j}\sum_{k\neq l} \omega_{ijk}\omega_{ijl}e_1\wedge e_k\wedge e_2 \wedge  e_l. 
    	\end{equation} 
        The last summation in \cref{eq:ab} is symmetric in $k$ and $l$, but the terms are antisymmetric in $k$ and $l$. Hence the summation cancels. So
        \begin{equation}\label{eq:tauab2}
            (e_1\wedge \omega * e_2\wedge \omega)^2 = \frac{1}{4}\left(\sum_{i<j<k}\omega_{ijk}^2\right)^2(e_1e_1+e_2e_2).
        \end{equation}
        For $r\in 1,2$, we also have
        \begin{multline*}
    		e_r\wedge \omega * e_r\wedge \omega = \sum_{i<j<k}\omega_{ijk}^2e_re_r+ \sum_{k,l}\sum_{i<j} \omega_{ijk}\omega_{ijl}e_k e_l \\- \frac18\sum_{i,j,k,l,m}\omega_{ijk}\omega_{ilm}e_j\wedge e_k \wedge e_l\wedge e_m
            \\ = \sum_{i<j<k}\omega_{ijk}^2e_re_r+ \sum_{k,l}\sum_{i<j} \omega_{ijk}\omega_{ijl}e_k e_l - \sum_{j<k<l<m}\sum_i(\omega_{ijk}\omega_{ilm} - \omega_{ijl}\omega_{ikm} +\omega_{ijm}\omega_{ikl})e_j\wedge e_k \wedge e_l\wedge e_m.
    	\end{multline*}
        The coefficient $\frac18$ in  the second line is because every termwise product is counted $4$ times. Now, because $\omega$ is a Cartan $3$-form, the coefficient in the last summation is zero by \cref{lem:cartan}(2).
        Hence
        \begin{equation}\label{eq:taua2b2}
           n\tau\left( (e_1\wedge \omega)^2 * (e_2\wedge \omega)^2\right)  = \sum_{k,l}\left(\sum_{i<j}\omega_{ijk}\omega_{ijl}\right)^2.
        \end{equation}
        Combining \cref{eq:tauab2,eq:taua2b2}, we get
    	\begin{equation}\label{eq:nortoncartan}
    	    nN(e_1\wedge \omega, e_2\wedge \omega )=  \sum_{k,l}\left(\sum_{i<j}\omega_{ijk}\omega_{ijl}\right)^2 
            - \frac{1}{2}\left(\sum_{i<j<k}\omega_{ijk}^2\right)^2.
    	\end{equation}
        It is not hard to see from \cref{lem:cartan}(1) that $\sum_{k,l}\left(\sum_{i<j}\omega_{ijk}\omega_{ijl}\right)^2  = d(\frac{1}{2})^2 = \frac{d}{4}$, and $\sum_{i<j<k}\omega_{ijk}^2 = \frac{1}{6}\sum_{i,j,k}\omega_{ijk}^2 = \frac{d}{6}$. Plugging this into \cref{eq:nortoncartan} gives
        \begin{equation*}
            nN(e_1\wedge \omega, e_2\wedge \omega ) = \frac{d}{4} - \frac{d^2}{72} = \frac{d(18-d)}{72}. 
        \end{equation*}
        There exist many compact semisimple Lie algebras of dimension $19$. For example, the Lie algebra $\mathfrak{so}_5 \oplus {\mathfrak{su}_2}^{\oplus 3}$ consisting of one orthogonal Lie algebra of dimension $5$ and three copies of the Lie algebra of $\mathrm{SU}_2$ has dimension $10 + 3\cdot 3 = 19$. This shows the Norton inequality cannot hold for $n\geq 21$.
\end{proof}
As mentioned in the introduction, this shows that generalized Griess algebras coming from unitary VOAs do not satisfy the Norton inequality in general.

\appendix

\section{A basis for $A((\mathfrak{e}_8)_\mathbb{C})$}\label{app:basis}

For the purpose of describing the basis of $A((\mathfrak{e}_8)_\mathbb{C})$, we refer to the $E_8$ root system described in \cref{sec:e8root} as $R=R_c \sqcup R_s$, which is composed of the $D_8$ root system
\[R_c = \{\pm \lambda_i \pm \lambda_j \mid 1\leq i<j \leq 8\}\] and the so called ``spin'' roots 
\[R_s= \left\{  \frac{1}{2}\left(\sum_{i=1}^8 (-1)^{\nu_i} \lambda_i \right) \middle| \sum_{i=1}^8 \nu_i \text{ even} \right\},\] 
which are actually the weights of the right-handed spin representation of type $D_n$. 

Given $\alpha = \lambda_i+\lambda_j\in R_c^+$ we designate the pair $\{i,j\}$ as the support of $\alpha$: $\mathrm{supp}(\alpha)= \{i,j\}$. We also use the notation $\alpha^\vee=\lambda_i - \lambda_j$ if $\alpha = \lambda_i+\lambda_j$. The following table lists the elements composing a basis for $A((\mathrm{e}_8)_\mathbb{C})$
\begin{table}[H]
    \centering
    
    \begin{tabular}{|c|c|c|}
        \hline
         Vector representation& Weight type & Number of such vectors \\
         \hline
         $S(X_\alpha,X_\mu)$ with $\alpha \in R_c, \mu\in R_s$ & $\tiny\frac{1}{2}(
             \pm \lambda_1 \pm \dots \pm 3\lambda_i 
             $&\\
         and $\langle \alpha,\mu \rangle =0$ &$\pm \lambda_{i+1}\pm \dots \pm \lambda_8
         )$& $8\times2^7=$ \\
         &  odd number of $-$ signs& $1024$\\
         \hline
         $S(X_\alpha,X_\beta)$ with $\alpha,\beta \in R_c$, &&\\ $\langle \alpha,\beta \rangle =0$ and & $\pm \lambda_i \pm \lambda_j \pm \lambda_k \pm \lambda_l$ &  $2^4\times\binom{8}{4}=$\\
          $\mathrm{supp}(\alpha)\cap\mathrm{supp}(\beta)=\emptyset$ &$i<j<k<l$& $1120$ \\
         \hline
         $S(X_{\pm \alpha^\vee}X_{\pm \alpha})$, $\alpha\in R_c^+$ & $\pm 2\lambda_i$ & \\
         $\alpha =\lambda_i +\lambda_j$, $\alpha^\vee = \lambda_i - \lambda_j$ &  $1 \leq i \leq 8$ & $16$\\
         \hline
         $S(H,X_\mu)$, $\mu \in R_s$ and $\mu(H)=0$ &  $\frac{1}{2}\left(\sum_{i=1}^8 (-1)^{\nu_i} \lambda_i \right)$  & $7\times 2^7$ \\
         &$  \sum_{i=1}^8 \nu_i$ even&\\
         \hline
         $S(H, X_\alpha)$, $\alpha\in R_c$, $\alpha(H)=0$ & $\pm \lambda_i \pm \lambda_j$   & $7\times 2^2 \times \binom{8}{2} =$  \\
         & $1\leq i<j\leq 8$ &$ 784$ \\
         \hline
         $S(H_{\lambda_i}H_{\lambda_j})$ $1\leq i \leq j \leq 8 $ & 0 & 36\\
        \hline        
    \end{tabular}
    
    \caption{A basis for $A(\mathfrak{e}_8)_\mathbb{C}$}
\end{table}

The fact that this is actually a basis has been computed in \cite[Theorem~6.1.6]{jariphd}.

In the next section, we will use this basis to compute eigenvalues of multiplication operators to complete the proof of \cref{lem:trU}.

\section{Eigenvalues of $M_x$ with $x = \frac{1}{|\lambda_1|^2}S(H_{\lambda_1}H_{\lambda_1})$}\label{app:Mxeig}

The following table lists the eigenvalues of $M_x$. This has been achieved by explicitly computing the product of $x = \frac{1}{|\lambda_1|^2}S(H_{\lambda_1}H_{\lambda_1})$ with each of the basis vectors given in Appendix~\ref{app:basis}. These are routine computations using the formula for the multiplication given in \eqref{eq:multformula}.
\begin{table}[H]
    \centering
    
    \begin{tabular}{|c|c|c|}
        \hline
        Weight type of basis vector & Eigenvalue of $M_x$ & Multiplicity  \\
        \hline
        $\frac{1}{2}(3\epsilon_1\lambda_1 + \sum_{k=2}^8\epsilon_k\lambda_k)$, $\epsilon_j\in \{\pm 1\}$, $\Pi_j \epsilon_j = -1$ & $ \frac{9}{16}$ & 128 \\
        \hline
        $\frac{1}{2}(3\epsilon_i\lambda_i + \sum_{k\neq i}\epsilon_k\lambda_k)$, $i\neq 1$ & $ \frac{1}{16}$ & 896 \\
        \hline
        $\pm \lambda_1\pm \lambda_i \pm \lambda_j \pm \lambda_k$, $1\leq i<j<k\leq 8 $ & $\frac{1}{4}$ & 560 \\
        \hline
        $\pm \lambda_i\pm \lambda_j \pm \lambda_k \pm \lambda_l$, $1< i<j<k<l\leq 8 $ & $0$ & 560 \\
        \hline
        $\pm 2 \lambda_1 $  & 1 & 2\\
        \hline
        $\pm 2 \lambda_k$, $2\leq k\leq 8 $ & 0 & 14\\
        \hline
        $S(H,X_\mu)$, $\mu = \frac{1}{2}\sum_j\epsilon_j\lambda_j$ and $\mu(H) = \lambda_1(H) = 0$ & $\frac{1}{16}$ & $768$\\
        \hline
        $S(H,X_\mu)$, $\mu = \frac{1}{2}\sum_j\epsilon_j\lambda_j$, $\mu(H) =0$ and $\lambda_1(H) \neq 0$ & $\frac{1}{2}$ & $128$\\
        \hline
        $S(H,X_\alpha)$, $\alpha = \pm \lambda_1 \pm \lambda_j $, $\alpha(H) =0$ and $ \lambda_1(H) \neq 0$ & $\frac{1}{2}$ & $28$\\
        \hline
        $S(H,X_\alpha)$, $\alpha = \pm \lambda_1 \pm \lambda_j $, $\alpha(H) =\lambda_1(H) = 0$ & $\frac{1}{4}$ & $168$\\
        \hline
        $S(H,X_\alpha)$, $\alpha = \pm \lambda_i \pm \lambda_j $, $i,j\geq2$, $ \lambda_1(H) \neq 0$ & $\frac{1}{2}$ & $84$\\
        \hline
        $S(H,X_\alpha)$, $\alpha = \pm \lambda_i \pm \lambda_j $, $i,j\geq2$, $ \lambda_1(H) =0$ & $0$ & $504$\\
        \hline
        $S(H_{\lambda_1},H_{\lambda_j})$, $j\geq2$& $\frac{1}{2}$ & $7$\\
        \hline
        $S(H_{\lambda_1},H_{\lambda_1})$ & $1$ & $1$\\
        \hline
        $S(H_{\lambda_i},H_{\lambda_j})$ $i,j \geq 2$ & 0 & 28 \\
        \hline  
    \end{tabular}
    \caption{Eigenvalues and multiplicities of $M_x$.}
    \label{tab:Mxeig}
\end{table}

Note that the last three rows are consistent with the fact that $\mathrm{S}^2 \mathfrak{h}$ is a Jordan algebra (\cite[Lemma~4.8]{chayet2020class}).

\begin{proof}[Proof of \cref{lem:trU}]
It was observed in \cite[Example~5.1]{chayet2020class} that $\tau(x,x) = \frac{h^\vee+1}{\dim(G)|\lambda_1|^4}K(H_{\lambda_1}H_{\lambda_1})^2 = \frac{h^\vee+1}{\dim(G)} = \frac{31}{248} = \frac{1}{8}$. From \cref{tab:Mxeig}, it is easy to compute $\mathrm{Tr}(M_x^2)$ and $\mathrm{Tr}(M_x^3)$ as sums of squares and cubes of eigenvalues of $M_x$. Plugging this into \eqref{eq:Mx23} shows that $a= 882$ and $b=297$.
\end{proof}

\section{Proof of \cref{lem:Gmeig}}\label{app:lem46}
Recall that we need to show that $v_{\omega_3}$ and $v_{\omega_1+\omega_8}$ defined in \cref{lem:Gmeig} are killed by all $X_\gamma$ for $\gamma \in R^+$.
To this end, we first observe that each $\gamma\in R^+$ falls into one of the following four classes of roots:
    \begin{itemize}
        \item $A^+ = \{\gamma \in R^+ \mid (\gamma,\tilde{\alpha})>0\}$,
        \item $B^+ = \{\beta\}$,
        \item $C^+ = \{\gamma \in R^+ \mid (\gamma,\tilde{\alpha}) = 0,(\gamma,\beta)>0 \text{ and } \gamma \neq \beta \}$,
        \item $D^+ = \{ \gamma \in R^+ \mid (\gamma,\tilde{\alpha}) = 0= (\gamma, \beta)\}$.
    \end{itemize}
    It should be noted that a lot of the computations rely on the fact that for two roots $\mu,\nu$, the sum is a root if and only if $(\mu,\nu)< 0$ and $\mu\neq -\nu$. Hence if $(\mu,\nu)\geq0$, we have $[X_\mu,X_\nu] = 0$. We will use this fact often without reference throughout this section.
\begin{enumerate}
    \item First we show that $X_\gamma(v_{\omega_3})=0$ for all $\gamma \in R^+$.
    \medskip
        \begin{enumerate}
            \item[\underline{$\gamma \in A^+$.}]
            
            Since $(\gamma,\tilde{\alpha})>0$, we have $[X_\gamma,X_{\tilde{\alpha}}] = 0$. It follows that the surviving bi-vector terms in the expression $X_\gamma(v_{\omega_3})$ all contain an element of the form $S(X_\mu X_{\tilde{\alpha}})$ with $(\mu,\tilde{\alpha})>0$. But these are necessarily zero by \cite[Lemma~3.6]{chayet2020class}.
            \medskip
            
            \item[\underline{$\gamma = \beta$.}]
            
                    This case is obvious from the definition of $v_{\omega_3}$.
            \medskip 
            
            \item[\underline{$\gamma \in C^+$.}]

            Suppose first that $(\gamma,\alpha_1)>0$, $\gamma\neq\alpha_1$. Then $\gamma = \alpha_1+\mu$ for some positive root $\mu$ and 
            \[(\gamma - \alpha_1, \beta) = \frac{|\beta|^2}{2}\left( \frac{2(\gamma,\beta)}{|\beta|^2} - \frac{2(\alpha_1, \beta)}{|\beta|^2}\right) = 0.\]
            Hence $[X_\gamma,\theta X_{\alpha_1}]$ and $X_\beta$ commute, so
            \[X_{\gamma}(v_{\omega_3}) = S(X_{\beta}X_{\tilde{\alpha}})\wedge S([[X_\gamma,\theta X_{\alpha_1}],X_\beta], X_{\tilde{\alpha}})=0.\]
            
            If $(\gamma,\alpha_1)\leq 0$ then obviously $X_\gamma(v_{\omega_3})=0$, since $\gamma- \alpha_1$ is then not a root.

            Now suppose $\gamma = \alpha_1$. Then 
            \[X_{\alpha_1}(v_{\omega_3})=S(X_{\beta}X_{\tilde{\alpha}})\wedge S([-H_{\alpha_1},X_\beta]X_{\tilde{\alpha}}) =0.\]
            \item[\underline{$\gamma \in D^+$.}]
            
            In this case, $\gamma = \lambda_j \pm \lambda_i$ with $1\leq i<j \leq 6$. The case $(\gamma,\alpha_1) > 0 $ does not occur. Indeed, otherwise $ \mu = \alpha_1-\gamma$ would be a root with $(\mu,\tilde{\alpha})=0$ and $(\mu,\beta) >0$, hence $\mu$ would be positive. But $\alpha_1$ is a simple root, so it cannot be a sum of the positive roots $\mu$ and $\gamma$. So $(\gamma,\alpha_1)\leq 0$, which implies $[X_\gamma,\theta X_{\alpha_1}] = 0$. This in turn gives $X_\gamma(v_{\omega_3})=0$.
            \bigskip
        \end{enumerate}

    \item Now, we show $X_\gamma(v_{\omega_1+\omega_8})=0$ for all $\gamma\in R^+$.
    \medskip
    
    \begin{enumerate}
        
            \item[\underline{$\gamma \in A^+$.}]
            
            As in the previous case, since $(\gamma,\tilde{\alpha})>0$ it follows that the bi-vector terms in the expression $X_\gamma(v_{\omega_1 + \omega_8})$ all contain an element of the form $S(X_\mu X_{\tilde{\alpha}})$ with $(\mu,\tilde{\alpha})>0$. But these are necessarily zero by \cite[Lemma~3.6]{chayet2020class}.

            \medskip
            
            \item[\underline{$\gamma = \beta$.}]
            
                    In this case, 
                    \begin{equation*}
                        X_\beta(v_{\omega_1+\omega_8}) = 2S(X_\beta X_{\tilde{\alpha}})\wedge S([X_\beta,H_\beta] X_{\tilde{\alpha}}) +\sum 0 = 0.
                    \end{equation*}
                    The terms in the summation are all zero, since for $\alpha \in C^+$ we have $(\beta ,\alpha) > 0$ and $(\beta,\beta-\alpha)>0$.
            \medskip
            
            \item[\underline{$\gamma \in C^+$.}]

            Here $\gamma \in C^+$ is one of the roots appearing the summation of the expression for $v_{\omega_1+\omega_8}$. Let us decompose in detail the terms in $v_{\omega_1+\omega_8}$:

            \begin{align*}
                v_{\omega_1+\omega_8} =& 2S(X_\beta X_{\tilde{\alpha}})\wedge S(H_\beta X_{\tilde{\alpha}})
                \\&+S(X_\gamma,X_{\tilde{\alpha}})\wedge S([\theta X_\gamma, X_\beta],X_{\tilde{\alpha}})  \\
                &+ S(X_{\beta-\gamma},X_{\tilde{\alpha}})\wedge S([\theta X_{\beta-\gamma}, X_\beta],X_{\tilde{\alpha}})\\
                &+ \sum_{(\alpha,\gamma) >0, \alpha \neq \gamma } S(X_\alpha,X_{\tilde{\alpha}})\wedge S([\theta X_\alpha, X_\beta],X_{\tilde{\alpha}})\\
                &+ \sum_{(\alpha,\gamma)=0} S(X_\alpha,X_{\tilde{\alpha}})\wedge S([\theta X_\alpha, X_{\beta}],X_{\tilde{\alpha}}).
            \end{align*}
            Note that if $\alpha\in C^+$ with $(\alpha,\gamma)<0$ then $\alpha+\gamma$ is a positive root with $(\beta,\alpha+\gamma) =|\beta|^2$, i.e.\@ this only occurs when $\alpha = \beta - \gamma$.

            Applying the root vector $X_\gamma$ to the expression above, we get annihilation of the last summation, since $X_\gamma$ commutes with all appearing root vectors. As for the summation over $\alpha$ with $(\alpha,\gamma) >0, \alpha \neq \gamma$, we note that $(\gamma - \alpha, \beta) = 0$, hence $[X_\gamma ,\theta X_\alpha]$ and $X_\beta$ commute. This implies $X_\gamma$ also kills that summation.

            We are left with
            \begin{align*}
                X_{\gamma}(v_{\omega_1+\omega_8}) =& -|\beta|^2S(X_\beta X_{\tilde{\alpha}})\wedge S(X_\gamma X_{\tilde{\alpha}})
                \\&+S(X_\gamma,X_{\tilde{\alpha}})\wedge S([-H_\gamma, X_\beta],X_{\tilde{\alpha}})  \\
                &+ S([X_\gamma,X_{\beta-\gamma}],X_{\tilde{\alpha}})\wedge S([\theta X_{\beta-\gamma}, X_\beta],X_{\tilde{\alpha}}).
            \end{align*} 
            Standard Lie algebra computations show that $[X_\gamma,X_{\beta-\gamma}] = NX_\beta$ and $ [\theta X_{\beta-\gamma}, X_\beta] = \overline{N}X_\gamma$ with $N\overline N = \frac{|\beta|^2}{2}$, hence 
            \begin{align*}
                X_{\gamma}(v_{\omega_1+\omega_8}) =& -|\beta|^2S(X_\beta X_{\tilde{\alpha}})\wedge S(X_\gamma X_{\tilde{\alpha}})
                \\&-\frac{|\beta|^2}{2}S(X_\gamma,X_{\tilde{\alpha}})\wedge S( X_\beta,X_{\tilde{\alpha}})  \\
                &+ \frac{|\beta|^2}{2}S(X_{\beta},X_{\tilde{\alpha}})\wedge S(X_\gamma,X_{\tilde{\alpha}}) \\
                =&0.
            \end{align*}
           
            \medskip
            
            \item[\underline{$\gamma \in D^+$.}]

            Finally, we consider the case when $(\gamma,\tilde{\alpha}) = (\gamma,\beta) = 0$. Given $\alpha \in C^+$, we have one of the three possibilities: $(\alpha,\gamma)>0$, $(\alpha,\gamma) <0 $ or $(\alpha,\gamma)=0$. If $(\alpha,\gamma)>0$ then $\alpha^\prime = \alpha - \gamma$ is a root with $(\alpha^\prime, \gamma) < 0$. Moreover, $\alpha^\prime\in C^+$ since $(\alpha^\prime,\tilde{\alpha}) = 0$ and $(\alpha^\prime,\beta)>0$ (which automatically makes it a positive root).
            
            The argument above shows there is a bijection between roots $\alpha\in C^+$ with $(\gamma,\alpha) >0 $ and roots $\alpha^\prime\in C^+$ with $(\gamma,\alpha^\prime)<0$.

            So, let us write $v_{\omega_1+\omega_8}$ according to the above observations.
            \begin{align*}
                v_{\omega_1+\omega_8} =& 2S(X_\beta X_{\tilde{\alpha}})\wedge S(H_\beta X_{\tilde{\alpha}})
                \\
                &+ \sum_{(\alpha,\gamma) >0 } S(X_\alpha,X_{\tilde{\alpha}})\wedge S([\theta X_\alpha, X_\beta],X_{\tilde{\alpha}})\\
                &+ \sum_{(\alpha,\gamma) >0 } S(X_{\alpha-\gamma},X_{\tilde{\alpha}})\wedge S([\theta X_{\alpha-\gamma}, X_\beta],X_{\tilde{\alpha}})\\
                &+ \sum_{(\alpha,\gamma)=0} S(X_\alpha,X_{\tilde{\alpha}})\wedge S([\theta X_\alpha, X_{\beta}],X_{\tilde{\alpha}}).
            \end{align*}
            Clearly, $X_\gamma$ annihilates both the first and the last terms, so we are left with
            \begin{align*}
                X_\gamma(v_{\omega_1+\omega_8}) =& + \sum_{(\alpha,\gamma) >0 } S(X_\alpha,X_{\tilde{\alpha}})\wedge S([[X_\gamma,\theta X_\alpha], X_\beta],X_{\tilde{\alpha}})\\
                &+ \sum_{(\alpha,\gamma) >0 } S([X_\gamma,X_{\alpha-\gamma}],X_{\tilde{\alpha}})\wedge S([\theta X_{\alpha-\gamma}, X_\beta],X_{\tilde{\alpha}}).
            \end{align*}

            Again, standard Lie algebra computations show that $[X_\gamma, X_{\alpha - \gamma}] = MX_\alpha$ and $[X_\gamma, \theta X_\alpha] =-M\theta X_{\alpha-\gamma}$  for some scalar $M$. Therefore,
            \begin{align*}
                X_\gamma(v_{\omega_1+\omega_8}) = 0.
            \end{align*}
        \end{enumerate}
\end{enumerate}
Hence both $v_{\omega_3}$ and $v_{\omega_1+\omega_8}$ are highest weight vectors, which is what we wanted to show.
\section{Expressing $N(x,y)$ into squares for $A(\mathfrak{so}_n)$}\label{app:sos}
Using the basis provided in \cref{rem:compactbasis}, we can express $N(x,y) = \tau(x^2y^2)-\tau((xy)^2)$ as a sum of squares. To do so, we introduce some notation. Write $[n]\coloneqq  \{1,\dots ,n\}$, and $\binom{[n]}{k}$ for the set of $k$-elements of $[n]$. Let $R$ denote the polynomial ring $R = \mathbb{R}[x_i,y_i,x_{ij},y_{ij},x_{ijkl},y_{ijkl} \mid \{i,j,k,l\} \in \binom{[n]}{4}]$. For $l>m$ integers, we introduce the $\mathrm{SO}_n$-equivariant maps $\Delta_m^{l}\colon \bigwedge^l V\times\bigwedge ^lV \to \bigwedge^{2m} V$ given by
\begin{multline*}
    \Delta_m^l(v_1\wedge \dots \wedge v_l, w_1\wedge \dots \wedge w_l) \\= \frac{1}{((l-m)!\,m!)^2}\sum_{\pi,\tau\in S_l} \begin{aligned}
        &\Delta(v_{\pi(1)}\wedge \dots \wedge v_{\pi(l-m)},w_{\tau(1)}\wedge\dots w_{\tau(l-m)})\\
        \cdot\, &v_{\pi(l-m+1)}\wedge \dots \wedge v_{\pi(l)} \wedge w_{\tau(l-m+1)} \wedge \dots w_{\tau(l)} 
    \end{aligned}.
\end{multline*}
Lastly, we also extend the notation $\xi_C$ from \cref{rem:compactbasis} to arbitrary subsets $C\subseteq [n]$. Concretely, if $C = \{i_1, \dots ,i_k\}$ with $i_1<\dots i_k$, we set $\xi_C = e_{i_1} \wedge \dots \wedge e_{i_k} \in \bigwedge^k V$.

\begin{lemma}
    Let $a = \sum_{i\in [n]} x_ip_i +\sum_{A\in \binom{[n]}{2}}x_A\eta_A+\sum_{B\in \binom{[n]}{4}}x_B\xi_B,b= \sum_{i\in [n]} y_ip_i +\sum_{A\in \binom{[n]}{2}}y_A\eta_A+\sum_{B\in \binom{[n]}{4}}y_B\xi_B \in A(\mathfrak{so}_n)\otimes R$. Then 
    \begin{multline}\label{eq:sos}
    2nN(a,b) = \sum_{A \in \binom{[n]}{2}} {f_A}^2 
    + \sum_{B \in \binom{[n]}{4}}  \sum_{i\in B} \frac{1}{8}{f_{B,i}}^2 + \sum_{C\in \binom{[n]}{6}} 2{
    f_C}^2 \\+ \sum_{A \in \binom{[n]}{2}} \frac{(20-n)}{(n-2)}{g_A}^2 + \sum_{A \in \binom{[n]}{2}} \sum_{k \in [n]\setminus A} 2{h_{A,k}}^2,
\end{multline}
for certain polynomials $f_A,f_{B,i},f_C,g_A,h_{A,k}$ given in \cref{tab:polys}.
\end{lemma}
\begin{proof}
    We will make some reductions to make the problem feasible, and then verify the reduced problem by computer.

    Note that both sides are polynomials of bidegree (2,2), i.e. any monomial in both the left-hand side and the right-hand side is of the form $x_Ix_Jy_Ky_L$ for some $I,J,K,L \in \binom{[n]}{1}\cup\binom{[n]}{2}\cup\binom{[n]}{4}$. To show that the left-hand side equals the right-hand side, it suffices to show that the coefficients in front of each monomial coincide.

    Now, we have a subgroup $S_n\subseteq \mathrm{SO}_n$ which acts by permuting the basis vectors $e_1$,\dots, $e_n$. A permutation $\pi$ acts on the algebra $A(\mathfrak{so}_n)$ by sending $p_i$ to $p_{\pi(i)}$, $\eta_A$ to $\eta_{\pi(A)}$ and $\xi_C$ to $\varepsilon_{\pi,C}\xi_C$ for certain $\varepsilon_{\pi,C}\in {\pm 1}$. Hence, it acts on the variables by 
    \[ \pi(x_A) \begin{cases}
       x_{\pi(A)} &\text{ when } |A|\leq 2,\\
       \varepsilon_{\pi,A}x_{\pi(A)} &\text{ when } |A|=4.
    \end{cases}\]
    More generally, we also have $\pi(\xi_C) = \varepsilon_{\pi,C}\xi_{\pi(C)}$.
    
     Since $S_n$  is a  subgroup of $\mathrm{SO}_n$, the action of a permutation in particular leaves the left-hand side invariant. Hence, if we show the right-hand side is invariant under the action of $S_n$, we only have to verify equality of coefficients corresponding to representatives of orbits of monomials under the action of $S_n$. We will do this by showing that any permutation permutes the squares occurring in the right-hand side. 
     
     Now, let $\pi\in S_n$ be a permutation. Since $f_A$ only contains variables $x_B$,$y_B$ with $|B|\leq 2$, it is clear that $\pi(f_A) = \pm f_{\pi(A)}$ where the sign depends on whether $\pi(i) < \pi(j)$ or $\pi(j)>\pi(i)$. Either way, since $\pi$ permutes two element subsets, we have that $\sum_{A\in \binom{[n]}{2}} f_A^2$ is $\pi$-invariant.

     For the second type of polynomials $f_{B,i}$ with $i\in B\in \binom{[n]}{4}$ we claim that $\pi(f_{B,i}) = \varepsilon_{\pi,B}f_{\pi(B),\pi(i)}$. To show this, it suffices to show the following three identities:
     \begin{itemize}
         \item $\sigma(\{i,k\},B)\varepsilon_{\pi,B\Delta \{i,k\}} = \sigma(\pi(\{i,k\}),\pi(B)\} \varepsilon_{\pi,B}$ for all $k\notin B$,
         \item $\sigma(\{j,k\},B)\varepsilon_{\pi,B\Delta \{j,k\}} = \sigma(\pi(\{j,k\}),\pi(B)\} \varepsilon_{\pi,B}$ for all $k\notin B$,
         \item$\sigma(B^\prime,B)\varepsilon_{\pi,B^\prime}\varepsilon_{\pi,B^\prime\Delta B} =\sigma(\pi(B),\pi(B^\prime))\varepsilon_B $ for all $B^\prime \in \binom{[n]}{4}$ with $|B\Delta B^\prime|=4$.
     \end{itemize}
     But all of these can be seen from the fact that $\pi$ is an algebra automorphism of $A(\mathfrak{so}_n)$ and the definition of $\sigma$ (see \cref{rem:compactbasis}). Hence, the second summation in the right-hand side of \eqref{eq:sos} is also $\pi$-invariant.

    To deal with the third type of polynomials $f_C$ with $C\in \binom{[n]}{6}$ we can use that the maps $\Delta^k_m$ are $S_n$-equivariant as they are $\mathrm{SO}_n$-equivariant. Hence,  
    \begin{multline*}
\Delta^6_0(\Delta^4_3(\xi_{\pi(A\cup\{i\})},\xi_{\pi(A^c\cup\{i\}})),\xi_{\pi(C)}) \\= \varepsilon_{\pi,C}\varepsilon_{\pi,A\cup\{i\}}\varepsilon_{\pi,A^c\cup\{i\}}\Delta^6_0(\Delta^4_3(\xi_{A\cup\{i\}},\xi_{A^c\cup\{i\}}),\xi_C),
    \end{multline*}
    Which shows that $\pi(f_C) = \varepsilon_{\pi,C} f_{\pi(C)}$.
    
Similar to the previous three, we have $\pi(g_A) = \varepsilon_{\pi,A}g_{\pi(A)}$ and $\pi(h_{A,k}) = \varepsilon_{\pi,A}h_{\pi(A),\pi(k)}$, which finally shows that the right-hand side is also invariant under the action of $S_n$.

Hence, we only have to verify equality of coefficients of monomials in the left-hand side and the right-hand side up to the action of $S_n$. But orbits of $S_n$ on monomials $x_Ix_Jy_Ky_L$ are determined by the configuration of the sets $I,J,K,L$, i.e. by the cardinality of the fifteen sets $I\setminus (J\cup K \cup L)$, $ I\cap J \setminus {K\cup L}$, $I\cap J \cap K \setminus {L}$, $I \cap J \cap K \cap L$ and so on. Lastly, it is also clear that swapping the variables $x_A$ and $y_A$ for all $A \in \binom{[n]}{1}\cup\binom{[n]}{2}\cup\binom{[n]}{4}$ leaves both sides invariant. Ultimately, this leaves 3065 monomials to check, which is done by the Magma \cite{magma} code found at \url{https://github.com/jaridsmt/chayet-desmet-master}.
\end{proof}
\begin{remark}
    Of course, verifying that the two sides in \eqref{eq:sos} are equal is the easy part. The hard part, i.e., finding the right-hand side, was done by using the SOSTOOLS MATLAB package \cite{sostools}. As the expression requires too many variables for MATLAB to work with, we manually set some well-chosen subset of variables to zero and patch together the partial expressions found this way.
\end{remark}
\begin{landscape}
\begin{table}
    \centering
    \begin{tabular}{|c|c|c|}
        \hline
        Notation & Type of index & Expression  \\
        \hline
        $f_{A}$& $\begin{aligned}
            A = \{i&,j\}\in \binom{[n]}{2} \\
            i&<j
        \end{aligned}$ & $ x_iy_A - x_Ay_i-   x_jy_A + x_Ay_j + \sum_{k\in [n]\setminus A} x_{\{i,k\}} y_{\{j,k\}} - x_{\{j,k\}}y_{\{i,k\}}$. \\
        \hline
        $f_{B,i}$ & $i\in B\in \binom{[n]}{4}$ & $\begin{aligned}
            &3\left(x_iy_B - x_By_i + \sum_{k\in [n]\setminus B}  \sigma(\{i,k\}, B)(x_{\{i,k\}}y_{B\Delta \{i,k\}} -y_{\{i,k\}}x_{B\Delta \{i,k\}})\right) \\
    &- \sum_{j\in B\setminus\{i\}} \left(x_jy_B- x_By_j  +\sum_{k\in [n]\setminus B} \sigma(\{j,k\}, B)(x_{\{j,k\}}y_{B\Delta \{j,k\}} -y_{\{j,k\}}x_{B\Delta \{j,k\}})\right) \\
    &+\sum_{\substack{B^\prime \in \binom{[n]}{4}\\ |B^\prime \Delta B|=4, i\in B^\prime}} 2\sigma(B^\prime,B)(x_{B^\prime}y_{B^{\prime}\Delta B} - x_{B^\prime\Delta B}y_{B^{\prime}}).
        \end{aligned}$ \\
    \hline
    $f_C$ &  $C\in \binom{[n]}{6}$ &  $\sum_{i\in [n]\setminus C, A \in \binom{C}{3}} \Delta^6_0(\Delta^4_3(\xi_{A\cup\{i\}},\xi_{A^c\cup\{i\}}),\xi_C)(x_{A\cup \{i\}}y_{A^c\cup \{i\}}- x_{A^c\cup \{i\})}y_{A\cup \{i\}}), \text{ where } A^c = C\setminus A$. \\
    \hline
    $g_A$ & $\begin{aligned}
            A = \{i&,j\}\in \binom{[n]}{2} \\
            i&<j
        \end{aligned}$ &$\sum_{C\in \binom{[n]\setminus A}{3}} \sigma(A,C\cup\{i\})(x_{C\cup\{i\}}y_{C\cup\{j\}}- x_{C\cup\{j\}}y_{C\cup\{i\}})$.\\
    \hline
    $h_{A,k}$ & $\begin{aligned}
            k\notin A = \{i&,j\}\in \binom{[n]}{2} \\
            i&<j
        \end{aligned}$&   $\begin{aligned}\frac{3}{n-2}g_A - &\sum_{k\in C\in \binom{[n]\setminus A}{3}} \sigma(A,C\cup\{i\})(x_{C\cup\{i\}}y_{C\cup\{j\}}- x_{C\cup\{j\}}y_{C\cup\{i\}}) \\& +\sum_{l\in [n]\setminus (A\cup\{k\})} \Delta^4_0(e_k\wedge e_l\wedge \xi_A, \xi_{\{k,l\}\cup A})(x_{\{k,l\}}y_{A\cup\{k,l\}}- x_{A\cup\{k,l\}}y_{\{k,l\}})\end{aligned} \text{, with } A= \{i,j\}$. \\
    \hline
    \end{tabular}
    \caption{Polynomials appearing in the SOS expression of $N(x,y)$.}
    \label{tab:polys}
\end{table}
\end{landscape}

\bibliographystyle{alpha}
\bibliography{sources.bib}

@book {bou46,
    AUTHOR = {Bourbaki, Nicolas},
     TITLE = {Lie groups and {L}ie algebras. {C}hapters 4--6},
    SERIES = {Elements of Mathematics (Berlin)},
      NOTE = {Translated from the 1968 French original by Andrew Pressley},
 PUBLISHER = {Springer-Verlag, Berlin},
      YEAR = {2002},
     PAGES = {xii+300},
      ISBN = {3-540-42650-7},
   MRCLASS = {17-01 (00A05 20E42 20F55 22-01)},
  MRNUMBER = {1890629},
       DOI = {10.1007/978-3-540-89394-3},
       URL = {https://doi.org/10.1007/978-3-540-89394-3},
}

@article {chayet2020class,
	AUTHOR = {Chayet, Maurice and Garibaldi, Skip},
	TITLE = {A class of continuous non-associative algebras arising from
	algebraic groups including {$E_8$}},
	JOURNAL = {Forum Math. Sigma},
	FJOURNAL = {Forum of Mathematics. Sigma},
	VOLUME = {9},
	YEAR = {2021},
	PAGES = {Paper No. e6},
	MRCLASS = {17B25 (17D99 20G41)},
	MRNUMBER = {4202491},
	DOI = {10.1017/fms.2020.66},
	URL = {https://doi.org/10.1017/fms.2020.66},
}

@article {dfox,
    AUTHOR = {Fox, Daniel J. F.},
     TITLE = {Sectional nonassociativity of metrized algebras},
   JOURNAL = {Ann. Mat. Pura Appl. (4)},
  FJOURNAL = {Annali di Matematica Pura ed Applicata. Series IV},
    VOLUME = {203},
      YEAR = {2024},
    NUMBER = {2},
     PAGES = {499--532},
      ISSN = {0373-3114,1618-1891},
   MRCLASS = {17A01 (17C37)},
  MRNUMBER = {4715309},
MRREVIEWER = {Harald\ Upmeier},
       DOI = {10.1007/s10231-023-01372-5},
       URL = {https://doi.org/10.1007/s10231-023-01372-5},
}

@misc{castilloramirez,
      title={Fusion rules from the {N}orton inequality}, 
      author={Alonso Castillo-Ramirez},
      year={2026},
      eprint={2607.03237},
      archivePrefix={arXiv},
      primaryClass={math.RA},
      url={https://arxiv.org/abs/2607.03237}, 
}

@book {ivanov,
    AUTHOR = {Ivanov, A. A.},
     TITLE = {The {M}onster group and {M}ajorana involutions},
    SERIES = {Cambridge Tracts in Mathematics},
    VOLUME = {176},
 PUBLISHER = {Cambridge University Press, Cambridge},
      YEAR = {2009},
     PAGES = {xiv+252},
      ISBN = {978-0-521-88994-0},
   MRCLASS = {20D08 (20-02 20D05 51E24)},
  MRNUMBER = {2503090},
MRREVIEWER = {J\"urgen\ M\"uller},
       DOI = {10.1017/CBO9780511576812},
       URL = {https://doi.org/10.1017/CBO9780511576812},
}

@article {miy,
    AUTHOR = {Miyamoto, Masahiko},
     TITLE = {Griess algebras and conformal vectors in vertex operator
              algebras},
   JOURNAL = {J. Algebra},
  FJOURNAL = {Journal of Algebra},
    VOLUME = {179},
      YEAR = {1996},
    NUMBER = {2},
     PAGES = {523--548},
      ISSN = {0021-8693,1090-266X},
   MRCLASS = {17B69 (17B68)},
  MRNUMBER = {1367861},
MRREVIEWER = {Chong\ Ying\ Dong},
       DOI = {10.1006/jabr.1996.0023},
       URL = {https://doi.org/10.1006/jabr.1996.0023},
}

@article {DMO,
    AUTHOR = {De Medts, Tom and Olyslager, Louis},
     TITLE = {Constructing {C}hayet-{G}aribaldi algebras from affine vertex
              algebras (including the 3876-dimensional algebra for {$E_8$})},
   JOURNAL = {Adv. Math.},
  FJOURNAL = {Advances in Mathematics},
    VOLUME = {503},
      YEAR = {2026},
     PAGES = {Paper No. 111189, 25},
      ISSN = {0001-8708,1090-2082},
   MRCLASS = {20G41 (17B45 17B69 20G05 20G15)},
  MRNUMBER = {5118427},
       DOI = {10.1016/j.aim.2026.111189},
       URL = {https://doi.org/10.1016/j.aim.2026.111189},
}

@misc{DO,
      title={Decompositions of {G}riess algebras beyond the {OZ} setting}, 
      author={Desmet, Jari and Olyslager, Louis},
      year={2026},
}

@misc{foxcartan,
      title={Sharp commutator bounds on complex simple {L}ie algebras: the {B}\"ottcher--{W}enzel inequality and the comass of the {C}artan $3$-form}, 
      author={Daniel J. F. Fox},
      year={2026},
      eprint={2610.11800},
      archivePrefix={arXiv},
      primaryClass={math.RT},
      url={https://arxiv.org/abs/2610.11800}, 
}

@article {DG2,
    AUTHOR = {Desmet, Jari},
     TITLE = {Non-associative {F}robenius algebras of type {$G_2$} and
              {$F_4$}},
   JOURNAL = {Transform. Groups},
  FJOURNAL = {Transformation Groups},
    VOLUME = {30},
      YEAR = {2025},
    NUMBER = {3},
     PAGES = {1135--1170},
      ISSN = {1083-4362,1531-586X},
   MRCLASS = {20G41 (17B10 17B40 17B60 20F29)},
  MRNUMBER = {4960070},
MRREVIEWER = {Skip\ Garibaldi},
       DOI = {10.1007/s00031-023-09792-6},
       URL = {https://doi.org/10.1007/s00031-023-09792-6},
}

@phdthesis{jariphd,
  author       = {Desmet, Jari}, 
  title        = {Non-associative aspects of algebraic groups},
  school       = {Ghent University},
  year         = 2025,
}

@article {conway,
    AUTHOR = {Conway, J. H.},
     TITLE = {A simple construction for the {F}ischer-{G}riess monster
              group},
   JOURNAL = {Invent. Math.},
  FJOURNAL = {Inventiones Mathematicae},
    VOLUME = {79},
      YEAR = {1985},
    NUMBER = {3},
     PAGES = {513--540},
      ISSN = {0020-9910,1432-1297},
   MRCLASS = {20D08},
  MRNUMBER = {782233},
MRREVIEWER = {Geoffrey\ Mason},
       DOI = {10.1007/BF01388521},
       URL = {https://doi.org/10.1007/BF01388521},
}

@article {Griess,
    AUTHOR = {Griess, Jr., Robert L.},
     TITLE = {The friendly giant},
   JOURNAL = {Invent. Math.},
  FJOURNAL = {Inventiones Mathematicae},
    VOLUME = {69},
      YEAR = {1982},
    NUMBER = {1},
     PAGES = {1--102},
      ISSN = {0020-9910,1432-1297},
   MRCLASS = {20D08},
  MRNUMBER = {671653},
MRREVIEWER = {George\ Glauberman},
       DOI = {10.1007/BF01389186},
       URL = {https://doi.org/10.1007/BF01389186},
}

@article {D55,
    AUTHOR = {Dynkin, E. B.},
     TITLE = {Semisimple subalgebras of semisimple {L}ie algebras},
   JOURNAL = {Mat. Sbornik N.S.},
  FJOURNAL = {Mat. Sbornik N.S.},
    VOLUME = {30/72},
      YEAR = {1952},
     PAGES = {349--462 (3 plates)},
   MRCLASS = {09.1X},
  MRNUMBER = {47629},
MRREVIEWER = {I.\ Kaplansky},
}

@book {FLM,
    AUTHOR = {Frenkel, Igor and Lepowsky, James and Meurman, Arne},
     TITLE = {Vertex operator algebras and the {M}onster},
    SERIES = {Pure and Applied Mathematics},
    VOLUME = {134},
 PUBLISHER = {Academic Press, Inc., Boston, MA},
      YEAR = {1988},
     PAGES = {liv+508},
      ISBN = {0-12-267065-5},
   MRCLASS = {17B65 (17B67 20D08 81D15 81E40)},
  MRNUMBER = {996026},
MRREVIEWER = {Kailash\ C.\ Misra},
}

@incollection {magma,
    AUTHOR = {Bosma, Wieb and Cannon, John and Playoust, Catherine},
     TITLE = {The {M}agma algebra system. {I}. {T}he user language},
      NOTE = {Computational algebra and number theory (London, 1993)},
   JOURNAL = {J. Symbolic Comput.},
  FJOURNAL = {Journal of Symbolic Computation},
    VOLUME = {24},
      YEAR = {1997},
    NUMBER = {3-4},
     PAGES = {235--265},
      ISSN = {0747-7171,1095-855X},
   MRCLASS = {68Q40},
  MRNUMBER = {1484478},
       DOI = {10.1006/jsco.1996.0125},
       URL = {https://doi.org/10.1006/jsco.1996.0125},
}

@manual{sagemath,
  Key          = {SageMath},
  Author       = {{The Sage Developers}},
  Title        = {{S}ageMath, the {S}age {M}athematics {S}oftware {S}ystem ({V}ersion 10.2)},
  note         = {{\tt https://www.sagemath.org}},
  Year         = {2023},
}

@manual{sostools,
author = {A. Papachristodoulou and J. Anderson and G. Valmorbida and S. Prajna and P. Seiler and P. A. Parrilo},
title = {{SOSTOOLS}: Sum of squares optimization toolbox for {MATLAB}},
note = {Available from \texttt{http://www.eng.ox.ac.uk/control/sostools}, 
        \texttt{http://www.cds.caltech.edu/sostools} and 
        \texttt{http://www.mit.edu/\~{}parrilo/sostools}},
year = {2013},
address = {\texttt{http://arxiv.org/abs/1310.4716}},
}

@book {bou13,
    AUTHOR = {Bourbaki, Nicolas},
     TITLE = {Lie groups and {L}ie algebras. {C}hapters 1--3},
    SERIES = {Elements of Mathematics (Berlin)},
      NOTE = {Translated from the French,
              Reprint of the 1975 edition},
 PUBLISHER = {Springer-Verlag, Berlin},
      YEAR = {1989},
     PAGES = {xviii+450},
      ISBN = {3-540-50218-1},
   MRCLASS = {17-01 (00A05 22-01)},
  MRNUMBER = {979493},
}

@article {young,
    AUTHOR = {Koike, Kazuhiko and Terada, Itaru},
     TITLE = {Young-diagrammatic methods for the representation theory of
              the classical groups of type {$B_n,\;C_n,\;D_n$}},
   JOURNAL = {J. Algebra},
  FJOURNAL = {Journal of Algebra},
    VOLUME = {107},
      YEAR = {1987},
    NUMBER = {2},
     PAGES = {466--511},
      ISSN = {0021-8693},
   MRCLASS = {22E46 (05A17 22E70)},
  MRNUMBER = {885807},
MRREVIEWER = {Ronald\ C.\ King},
       DOI = {10.1016/0021-8693(87)90099-8},
       URL = {https://doi.org/10.1016/0021-8693(87)90099-8},
}
\end{document}